\documentclass[11pt,reqno,a4paper]{amsart}
\usepackage{textcomp,microtype,lmodern,mathrsfs,fbb,scalerel,stackengine,marginnote}
\usepackage{amsmath}
\usepackage{amsfonts}
\usepackage{amssymb}
\usepackage{amsthm}
\usepackage{url}
\usepackage{graphicx}
\usepackage[noadjust]{cite}
\usepackage{caption}
\usepackage{subfig}
\usepackage{dutchcal}
\usepackage{bbm}
\usepackage{tikz}
\usetikzlibrary{decorations.pathreplacing}
\usepackage[T1]{fontenc}
\usepackage[utf8]{inputenc}
\usepackage{csquotes}
\usepackage{mathtools,apptools}
\usepackage{pdfpages}
\usepackage[top=.8in, bottom=.8in, left=1.1in, right=1.1in]{geometry}
\usepackage{fancyhdr}
\usepackage{nicefrac}
\usepackage{tikz-cd}
\usepackage{esint,dsfont}
\usepackage[backref=page]{hyperref}
\hypersetup{breaklinks=true,hypertexnames=false,colorlinks=true,urlcolor=green!50!blue,citecolor=green!50!blue,linkcolor=green!50!blue,bookmarksnumbered,bookmarksopen}
\usepackage{orcidlink}
\DeclareFontFamily{U}{mathx}{}
\DeclareFontShape{U}{mathx}{m}{n}{ <-> mathx10 }{}
\DeclareSymbolFont{mathx}{U}{mathx}{m}{n}
\DeclareFontSubstitution{U}{mathx}{m}{n}
\DeclareMathAccent{\widecheck}{0}{mathx}{"71}
\DeclareMathOperator{\supp}{supp}
\theoremstyle{plain}
\newtheorem{theorem}{Theorem}[section]

\newtheorem{lemma}[theorem]{Lemma}

\newtheorem{remark}[theorem]{Remark}

\newtheorem{proposition}[theorem]{Proposition}

\numberwithin{equation}{section}
\newcommand{\Hh}{\mathbb H}
\newcommand{\Hhn}{\mathbb H^n}

\newcommand{\Qp}{Q_p}
\newcommand{\Sp}{S_{p}}
\newcommand{\Sh}{S_{\Hh}(n,p)}
\newcommand{\png}{p_{\normalfont\texttt{\tiny Ng}}}
\newcommand{\pstar}{p^{\star}}

\newcommand{\R}{\mathbb R}

\newcommand{\Rn}{\R^n}
\newcommand{\ccr}{C_c^\infty(\Rn)}
\newcommand{\cch}{C_c^\infty(\Hhn)}

\newcommand{\Qlambda}[2]{Q_{#1,#2}}
\newcommand{\SH}[1]{S_{\Hh}(n,#1)}
\newcommand{\SN}[1]{S_{#1}}

\allowdisplaybreaks

\begin{document}
\title[A blow-up and compactness approach to the $L^p$-Poincar\'e--Sobolev inequality on $\mathbb{H}^n$]{A blow-up and compactness approach to the $L^p$-Poincar\'e--Sobolev inequality on $\mathbb{H}^n$}
\author{Utsab Sarkar}

\address{\orcidlink{0000-0003-4343-0724}\,\textbf{Utsab Sarkar} Department of Mathematics, Indian Institute of Technology Bombay, Powai, Mumbai 400076, Maharashtra, India. \normalfont\emph{Email address}: \texttt{utsab@math.iitb.ac.in, reachutsab@gmail.com}}

\begin{abstract}
How much of the Poincar\'e term can be subtracted on hyperbolic space without changing the sharp Euclidean Sobolev constant? For $n\geq5$, we show that the full $L^p$-Poincar\'e term can still be subtracted for $p$ in an interval just below $2n/(n-1)$, the lower endpoint of Nguyen's range. In dimension four, our argument recovers the known equality of the sharp constants for $p$ in a left neighborhood of $8/3$. The proof combines compactness, an adapted Pohozaev balance, and two-scale decay estimates for concentrating radial extremals of regularized problems. To rule out concentration, we use a positive second-order coefficient for $n\geq6$ and an annular flux estimate for $n=4,5$. We also prove that, for every $1<p<n$, the sharp constant after subtracting the full Poincar\'e term is not attained in $D^{1,p}(\mathbb H^n)$.
\end{abstract}

\maketitle
\tableofcontents

\section{Introduction}
\label{sec:introduction}

The sharp Sobolev constant on hyperbolic space is the same as in Euclidean space \cite{Aubin1998}. The question changes when one subtracts the full $L^p$-Poincar\'e term from the Dirichlet integral. The Euclidean constant survives this subtraction in some ranges of $p$, but not in others. For example, it does not survive at $p=2$ in dimensions $n\geq4$ \cite{TertikasTintarev}. This naturally raises the question of how far towards $p=2$ the Euclidean Sobolev constant can be preserved at the spectral edge.

Let $(\Hhn,g)$ be the $n$-dimensional hyperbolic space of constant sectional curvature $-1$. For $1<p<n$, set
\[
\pstar=\frac{np}{n-p},\qquad
\Lambda_p=\left(\frac{n-1}{p}\right)^p,\qquad
\theta_p=\frac{p}{\pstar}=\frac{n-p}{n}.
\]

Here $\Lambda_p$ is the optimal constant in the $L^p$-Poincar\'e inequality \cite{Mckean1970,Strichartz1983,Nguyen2018} and is never attained by a nonzero function in $W^{1,p}(\Hhn)$; see e.g. \cite[Theorem~1.1 with $m=1$]{NgoNguyen2019}. Write
\[
\Qp(u)=\int_{\Hhn}|\nabla_g u|^p\,dV_g-\Lambda_p\int_{\Hhn}|u|^p\,dV_g,\qquad
\Sh=\inf_{0\ne u\in\cch}\frac{\Qp(u)}{\|u\|_{L^{\pstar}(\Hhn)}^p}.
\]

We denote the sharp Euclidean Sobolev constant by
\[
\Sp=\inf_{0\ne v\in\ccr}\frac{\|\nabla v\|_{L^p(\Rn)}^p}{\|v\|_{L^{\pstar}(\Rn)}^p}.
\]

The sharp Euclidean inequality is due to Aubin and Talenti \cite{Aubin1976,Talenti1976}. In the hyperbolic setting, the Euclidean isoperimetric lower bound yields the same inequality via rearrangement \cite[pp.~1120--1121]{AubinDruetHebey1998}; see also \cite[Theorem~2.28]{Aubin1998}. Concentration in small geodesic balls establishes sharpness and, in particular, gives $\Sh\leq\Sp$ for every $1<p<n$ (Lemma~\ref{lem:upper-bound-euclidean}). The question of when equality holds falls naturally within the problem of simultaneous sharpness in the $AB$-programme of Druet and Hebey \cite{DruetHebey2002}; for a discussion in the hyperbolic setting, see also \cite{SandeepSurvey2026}. Do, Ganguly, Lam, and Lu showed that, for $2\leq p<n$, a positive multiple of the $L^p$ term may be subtracted while retaining the sharp Euclidean constant $\Sp$ \cite[Theorem~1.1]{DoGangulyLamLu2026}. In their subsequent work, they established the positivity of $\Sh$ for every $n\geq3$ and $1<p<n$ \cite[Corollary~1.1]{DoGangulyLamLu}. We ask for which exponents $p$ the constant $\Sh$ coincides with $\Sp$.

Nguyen found a remarkable exponent $\png\coloneqq 2n/(n-1)$ and proved that $\Sh=\Sp$ for $n\geq4$ and $\png\leq p<n$. Although the restriction $p\geq\png$ is sharp for the pointwise comparison underlying his proof, Nguyen observed that it need not be optimal for the inequality itself and raised the question of determining the smallest exponent above which equality holds throughout. We show that equality persists below $\png$ in every dimension $n\geq4$.

\begin{theorem}[Extension below $\png$]\label{thm:main}
Fix $n\geq4$. There exists $\epsilon_n>0$ such that
\[
\Sh=\Sp\quad\text{for every}\quad p\in(\png-\epsilon_n,\png].
\]
\end{theorem}

The proof gives no explicit value for $\epsilon_n$. The extension below $\png$ is new in dimensions $n\geq5$. In dimension four, Do, Ganguly, Lam, and Lu had already established equality for $(1+\sqrt{13})/2\leq p<4$, a range that contains a left-neighbourhood of the Nguyen exponent $8/3$. Our argument thus provides an alternative proof in a neighbourhood of this exponent. In dimensions $n\geq5$, however, the range established in \cite[Theorem~1.1]{DoGangulyLamLu} is contained in that of Nguyen.

\smallskip
\noindent\textbf{Known ranges.}
In dimension $n=3$ and $p=2$, Benguria, Frank, and Loss \cite[Theorem~1.1]{BenguriaFrankLoss} established the identity $S_{\Hh}(3,2)=S_2$ in the equivalent Hardy--Sobolev--Maz'ya half-space formulation \cite{Mazya85}. In contrast, for $n\geq4$, the strict inequality $S_{\Hh}(n,2)<S_2$ follows from a more general result of Hebey \cite[Proposition~5.1]{Hebey2000}; a direct proof in the half-space setting was given by Tertikas and Tintarev \cite[Lemma~2.2(ii)]{TertikasTintarev}. Do, Ganguly, Lam, and Lu extended the equality to the range $2\leq p<3$ in dimension three, and established strict inequality for $n\geq3$ and $1<p<\min\{2,\sqrt n\}$ \cite[Theorems~1.1 and 1.4]{DoGangulyLamLu}. Proposition~\ref{prop:extension-dim3} below extends this strict inequality to the endpoint $p=\sqrt{3}$ through a logarithmic contribution in the bubble expansion, and hence, by openness, to a right-neighbourhood of this exponent in dimension three. At the limiting exponent $p=1$, the additive inequality with both constants sharp fails for $n\geq3$; see \cite[Proposition~8.1]{DoGangulyLamLu}.

For each fixed nonzero $u\in\cch$, the quotient defining $\Sh$ is continuous in $p$ on $(1,n)$. Its infimum is therefore upper semicontinuous, and $\Sp$ is continuous by Lemma~\ref{lem:euclidean-continuity}. Since $\Sh\leq\Sp$, strict inequality holds on an open set and equality on a relatively closed set. For $n\geq4$, we may thus choose $\eta_n>0$ so that strict inequality holds on $(1,2+\eta_n]$. Theorem~\ref{thm:main} and Nguyen's result then give equality on $[\png-\epsilon_n,n)$, including the left endpoint by closedness. The resulting ranges are as follows, with $a_4=(1+\sqrt{13})/2$.
\[
\begin{array}{c|c|c|c}
 n & \Sh<\Sp & \Sh=\Sp & \begin{gathered}\text{Exponent gap}\end{gathered}\\ \hline
 3 & (1,\sqrt{3}+\eta_3] & [2,3) & (\sqrt{3}+\eta_3,2)\\
 4 & (1,2+\eta_4] & [a_4,4) & (2+\eta_4,a_4)\\
 n\geq5 & (1,2+\eta_n] & [\png-\epsilon_n,n) & (2+\eta_n,\png-\epsilon_n)
\end{array}
\]

The last column records the intervals between the stated bounds. Openness extends each strict range beyond its displayed endpoint, but a complete classification of these intervals remains open to our knowledge.

For each $n\geq4$, there is therefore a smallest $p_c(n)$ such that equality holds for all $p\in[p_c(n),n)$, and $2<p_c(n)<\png$. In dimension four the known range gives $p_c(4)\leq a_4$. It would be interesting to determine the precise value of $p_c(n)$, and whether equality can also hold for some $p<p_c(n)$.

\smallskip
\noindent\textbf{Attainment.} We now turn to the question of attainment of $\Sh$ in the Sobolev space $D^{1,p}(\Hhn)$.

\begin{theorem}[Nonattainment]\label{thm:nonattainment}
For every $1<p<n$, the infimum defining $\Sh$ is not attained by any nonzero function in $D^{1,p}(\Hhn)$.
\end{theorem}

The nonattainment in the equality ranges of Nguyen and of Do, Ganguly, Lam, and Lu was already part of their results cited above. Theorem~\ref{thm:nonattainment} also covers exponents outside those ranges, including the ranges where $\Sh<\Sp$. The proof uses the radial Euler--Lagrange equation at $\lambda=\Lambda_p$. For $p=2$, Mancini and Sandeep \cite[Theorem~1.1]{ManciniSandeep} ruled out positive solutions in $H^1(\Hhn)$ at $\lambda=\Lambda_2$. In the completion of $\cch$ for the norm $Q_2(u)^{1/2}$, the infimum remains unattained for $n=3$ \cite[Theorem~1.1]{BenguriaFrankLoss}, while Mancini and Sandeep proved attainment for $n\geq4$ \cite[Theorems~1.5 and~5.2]{ManciniSandeep}. See also \cite[Theorem~1.2]{TertikasTintarev} where the change of function $v=x_n^{-(n-2)/2}u$ identifies this with attainment in the half-space problem.

For $p\neq2$, the functional $\Qp(\cdot)^{1/p}$ does not define a norm on $\cch$ (Remark~\ref{rem:different completion}). Thus, unlike in the quadratic case, the question of attainment in a larger energy space requires specifying a suitable topology and an extension of $\Qp$ that preserves the sharp constant. In particular, atleast for $p\in[p_c(n),\png)$ when $n\geq4$, the question of attainment in such a space remains to be investigated.

At the endpoint $p=1$, Beckner established a sharp inequality combining the Poincar\'e and bounded-variation Sobolev terms in a different form \cite{Beckner2015}. For related logarithmic Sobolev and Beckner inequalities, we refer to \cite{DoGangulyLamLu2026}, and for borderline Sobolev inequalities on $\mathbb H^2$, to \cite{MugelliTalenti}. Hyperbolic Trudinger--Moser and Hardy--Trudinger--Moser inequalities have been studied in \cite{ManciniSandeepTintarev2013,LiangLuWangYang2020}. A related dependence on the ambient dimension arises in the study of sharp higher-order Hardy--Sobolev--Maz'ya constants; see \cite{LuYang2022}.

The sharp Poincar\'e inequality also admits Hardy-type remainder terms \cite{BerchioDAmbrosioGangulyGrillo2017}. For higher-order Poincar\'e inequalities, including Hardy and Rellich terms, see \cite{BerchioGanguly2016,BerchioGangulyGrillo2017,NgoNguyen2019}. Nguyen's second-order and Lorentz--Sobolev results give other extensions of the first-order inequalities considered here \cite{NguyenSecondOrder,NguyenLorentz}.

\smallskip
\noindent\textbf{Idea of the proof.}
The difficulty in extending the equality regime below $\png$ is twofold: the loss of coercivity at the spectral edge and the scale invariance of the limiting Euclidean problem. Assuming a strict gap along a sequence $p_j\uparrow\png$, we recover coercivity by approaching the sharp Poincar\'e constant from below. The results of Dutta and Sandeep \cite[Theorem~1.1 and proof of Theorem~6.3]{DuttaSandeep} allow us to work with positive radial extremals, although their decay estimates are not uniform in this limiting regime.

Our first idea is to factor out the critical exponential decay dictated by the bottom of the spectrum. The resulting ground-state representation reveals a nonnegative energy density, which prevents the escape of critical mass to hyperbolic infinity. In the absence of concentration, the limiting profile need not belong to the ordinary Sobolev space. A suitable logarithmic cutoff, together with the ground-state energy estimates, allows us to approximate the limiting profile without loss of energy. Nguyen's derivative remainder provides the necessary rigidity to rule out the finite-scale alternative.

In the concentrating regime, the limiting Talenti profile saturates the Euclidean Sobolev inequality, so the exclusion of concentration hinges on the sign of the geometric correction. We employ an adapted Pohozaev identity with a noncompact multiplier to the rescaled hyperbolic volume density. This eliminates the Poincar\'e term and reveals a positive geometric kernel (Lemma~\ref{lem:adapted-kernel-positivity}). To control the competing critical-mass defect, we construct a supersolution that captures the transition from polynomial decay at the Euclidean scale to exponential decay at the hyperbolic scale (Lemma~\ref{lem:two-scale-decay}).

The mechanism determining the sign of the energy defect depends on the dimension. For $n\geq6$, the relevant weighted Euclidean moments are finite, and a second-order calculation yields a positive coefficient \eqref{eq:endpoint-adapted-coefficient}. For $n=4,5$, the gradient moment diverges, and the monotonicity of the radial flux instead produces an annular contribution that dominates the critical-mass defect. In both cases, the geometric correction forces the energy above the sharp Euclidean level, contradicting the assumed strict gap.

Nonattainment follows from the analysis of the radial Euler--Lagrange equation at the spectral edge, which yields a lower bound on the decay of any hypothetical extremal that precludes its $L^p$-integrability.

The distinction between our finite-scale and concentrating regimes is in the spirit of Lions' concentration-compactness principle \cite{Lions1984a,Lions1984b}. For related compactness and stability phenomena in the semilinear Poincar\'e--Sobolev setting, we refer to \cite{BhaktaSandeep2012,BhaktaGangulyKarmakarMazumdar2025a,BhaktaGangulyKarmakarMazumdar2025b}. The role of geometric corrections in governing concentration also appears in our work on the Escobar functional \cite{MukherjeeSarkar2026a,MukherjeeSarkar2026b}. Here, however, concentration occurs in the interior, and the relevant geometric correction is identified through an adapted Pohozaev identity.

Section~\ref{sec:preliminaries} collects the preliminary material. Section~\ref{sec:step1} develops the regularization and ground-state estimates, while Section~\ref{sec:step2} establishes the adapted Pohozaev identity and the positivity of its geometric kernel. Section~\ref{sec:step3} treats the finite-scale and concentrating alternatives. The main theorems are proved in Section~\ref{sec:proofs}, and Appendix~\ref{app:second-order} contains the computation of the second-order coefficient.

\section{Preliminaries}
\label{sec:preliminaries}

Fix a pole $o\in\Hhn$ and write $r=d_g(x,o)$. In geodesic polar coordinates, $g=dr^2+(\sinh r)^2g_{\mathbb S^{n-1}}$ and $dV_g=(\sinh r)^{n-1}\,dr\,d\omega$. For radial $u=u(r)$, one has \[|\nabla_g u| = \sqrt{g(\nabla_g u, \nabla_g u)}=\sqrt{g(u'(r)\partial_r, u'(r)\partial_r)}=\sqrt{(u'(r))^2 g(\partial_r, \partial_r)}=|u'(r)|.\] 

Consequently
\begin{equation}
\int_{\Hhn}|\nabla_g u|^p\,dV_g
=\omega_{n-1}\int_0^\infty |u'(r)|^p(\sinh r)^{n-1}\,dr,
\qquad
\omega_{n-1}\coloneqq|\mathbb S^{n-1}|.\label{eq:radial-change-of-variable}
\end{equation}

\begin{lemma}[Upper bound by the Euclidean constant]
\label{lem:upper-bound-euclidean}
For every $1<p<n$, one has $\Sh\le\Sp$.
\end{lemma}

\begin{proof}
Fix $\varphi\in\ccr\setminus\{0\}$ and $R>0$ such that
$\supp\varphi\subset B_R$. In normal coordinates at $o$, define $\varphi_\varepsilon(\exp_o(\varepsilon y))
\coloneqq\varepsilon^{-(n-p)/p}\varphi(y)$. For $|y|\le R$,
\[
g_{ij}(\varepsilon y)=\delta_{ij}+O(\varepsilon^2|y|^2),
\qquad
\sqrt{\det g(\varepsilon y)}=1+O(\varepsilon^2|y|^2).
\]

Consequently,
\[
\int_{\Hhn}|\nabla_g\varphi_\varepsilon|^p\,dV_g
=\int_{\Rn}|\nabla\varphi|^p\,dy+O(\varepsilon^2),
\]
\[
\int_{\Hhn}|\varphi_\varepsilon|^{\pstar}\,dV_g
=\int_{\Rn}|\varphi|^{\pstar}\,dy+O(\varepsilon^2),
\]
and
\[
\int_{\Hhn}|\varphi_\varepsilon|^p\,dV_g
=O(\varepsilon^p).
\]

Therefore
\[
\lim_{\varepsilon\downarrow0}
\frac{\Qp(\varphi_\varepsilon)}{\|\varphi_\varepsilon\|_{\pstar}^p}
=
\frac{\int_{\Rn}|\nabla\varphi|^p\,dy}
{\left(\int_{\Rn}|\varphi|^{\pstar}\,dy\right)^{p/\pstar}}.
\]

Taking the infimum over $\varphi$ gives $\Sh\le\Sp$.
\end{proof}

\subsection{Euclidean bubbles}
\label{subsec:euclidean-bubbles}

For $1<p<n$, the positive radial Euclidean extremals are classified by Talenti \cite[Theorem, pp.~353--354]{Talenti1976}. In the radial normalization for which
$-\Delta_pU_p=U_p^{\pstar-1}$, we take
\begin{equation}
U_p(r)=c_{n,p}(1+r^{p/(p-1)})^{-(n-p)/p},
\label{eq:euclidean-bubble-form}
\end{equation}
where
\begin{equation}\label{def:c_p}
c_{n,p}\coloneqq
\left[n^{1/p}\left(\frac{n-p}{p-1}\right)^{(p-1)/p}\right]^{(n-p)/p}.
\end{equation}

Its derivative is
\begin{equation}\label{eq:euclidean-bubble-derivative}
|U_p'(r)|
=c_{n,p}\frac{n-p}{p-1}
 r^{1/(p-1)}(1+r^{p/(p-1)})^{-n/p}.
\end{equation}

Hence, 
\begin{equation*}
U_p(r)\asymp1,\quad |U_p'(r)|\asymp r^{1/(p-1)}
\qquad(0<r\le1)
\end{equation*}
while
\begin{equation}
U_p(r)\asymp r^{-(n-p)/(p-1)},
\qquad
|U_p'(r)|\asymp r^{-(n-1)/(p-1)}
\qquad(r\ge1),
\label{eq:euclidean-bubble-large-radius}
\end{equation}

We write
\begin{equation}
\mathrm{B}(x,y)\coloneqq\int_0^1t^{x-1}(1-t)^{y-1}\,dt
\qquad(x,y>0)
\label{def:beta-function}
\end{equation}
for Euler's beta function. Then the euclidean sharp Sobolev constant $\Sp$ (see Lemma \ref{lem:beta-formulas}) is expressed as
\begin{equation}
\Sp=(\omega_{n-1}M_{0,p})^{p/n},
\qquad
M_{0,p}=c_{n,p}^{\,\pstar}\frac{p-1}{p}
\mathrm{B}\left(\frac{n(p-1)}p,\frac np\right).\label{eq:euclidean-sobolev-constant}
\end{equation}

\begin{lemma}[Continuity of $\Sp$]
\label{lem:euclidean-continuity}
The map $p\mapsto\Sp$ is continuous on $(1,n)$.
\end{lemma}

\begin{proof}
By \eqref{def:c_p} and \eqref{eq:euclidean-sobolev-constant}, the conclusion follows immediately.
\end{proof}

\section{Regularized extremals and endpoint compactness}
\label{sec:step1}

Fix $n\ge4$ and choose $\delta_n>0$ so that
\begin{equation}
0<\delta_n<\png-2=\frac{2}{n-1},
\qquad
I\coloneqq[\png-\delta_n,\png]\Subset(2,n).
\label{eq:parameter-interval}
\end{equation}

For $n\ge6$ one has $I\Subset(2,(n+2)/3)$. This additional restriction is available only in higher dimensions. Indeed, $\frac{n+2}{3}-\png=\frac{n(n-6)+n-2}{3(n-1)}>0$ for integers $n\ge6$, whereas this difference is negative for $n=4,5$.

Define the homogeneous Sobolev space
\[
D^{1,p}(\Hhn)
\coloneqq\overline{\cch}^{\|\nabla_g\cdot\|_{L^p(\Hhn)}}.
\]

For $0\le\lambda<\Lambda_p$, put
\[
\Qlambda{\lambda}{p}(u)
\coloneqq\int_{\Hhn}|\nabla_g u|^p\,dV_g-
\lambda\int_{\Hhn}|u|^p\,dV_g,
\]
and define
\[
S_{\lambda,p}
\coloneqq\inf_{0\ne u\in\cch}
\frac{\Qlambda{\lambda}{p}(u)}{\|u\|_{\pstar}^p}.
\]

\begin{lemma}[Monotonicity and endpoint continuity]
\label{lem:S-lambda-continuity}
For fixed $p\in I$, $\lambda\mapsto S_{\lambda,p}$ is nonincreasing on
$[0,\Lambda_p)$ and
\[
\lim_{\lambda\uparrow\Lambda_p}S_{\lambda,p}=\Sh.
\]
\end{lemma}

\begin{proof}
If $0\le\lambda_1<\lambda_2<\Lambda_p$, then
\[
\int|\nabla_gu|^p-\lambda_2\int|u|^p
\le
\int|\nabla_gu|^p-\lambda_1\int|u|^p
\]
for every $u$, so $S_{\lambda_2,p}\le S_{\lambda_1,p}$. For every $\lambda<\Lambda_p$, one has $Q_{\lambda,p}(u)\ge \Qp(u)$, hence $S_{\lambda,p}\ge\Sh$ and consequently $\liminf_{\lambda\uparrow\Lambda_p}S_{\lambda,p}\ge\Sh$.

Conversely, fix $\eta>0$ and choose $u\in\cch$ with $\|u\|_{\pstar}=1$ and $\Qp(u)\le\Sh+\eta$. Then $S_{\lambda,p}\le\Qp(u)+(\Lambda_p-\lambda)\|u\|_p^p$. Thus $\limsup_{\lambda\uparrow\Lambda_p}S_{\lambda,p}\le\Sh+\eta$. 

Letting $\eta\downarrow0$, together with the previous lower bound, gives $\lim_{\lambda\uparrow\Lambda_p}S_{\lambda,p}=\Sh$.
\end{proof}

\begin{lemma}[Positivity of the regularized sharp constant]
For $p\in I$ and $0\le\lambda<\Lambda_p$, it holds $S_{\lambda,p}>0$.
\end{lemma}

\begin{proof}
On $\Hhn$, combining the $L^p$-Sobolev inequality $\|u\|_{\pstar}\le \Sp^{-1/p}\|\nabla_g u\|_{p}$, and the $L^p$-Poincar\'e inequality $\|u\|_p\le\Lambda_p^{-1/p}\|\nabla_g u\|_p$, gives for all $u\in\cch$,
\[
\Qlambda{\lambda}{p}(u)
\ge
\Big(1-\frac{\lambda}{\Lambda_p}\Big)
\int_{\Hhn}|\nabla_g u|^p\,dV_g
\ge
\Sp\Big(1-\frac{\lambda}{\Lambda_p}\Big)
\|u\|_{\pstar}^p.
\]

Taking the infimum proves the claim. By the Sobolev and Poincar\'e inequalities just used, convergence in the gradient norm on $\cch$ implies convergence in both $L^{\pstar}$ and $L^p$. Thus the inequalities defining $S_{\lambda,p}$ and $\Sh$ extend by density to $D^{1,p}(\Hhn)$, with the same infima.
\end{proof}

\begin{proposition}[Regularized extremals]
\label{prop:regularized-extremals}
Let $p\in I$ and $0<\lambda<\Lambda_p$. If $S_{\lambda,p}<\Sp$, then $S_{\lambda,p}$ is attained by a positive function $u_{\lambda,p}\in D^{1,p}(\Hhn)$. After normalization, $\|u_{\lambda,p}\|_{\pstar}=1$, and
\begin{equation}
-\Delta_{p,g}u_{\lambda,p}-\lambda u_{\lambda,p}^{p-1}
=S_{\lambda,p}u_{\lambda,p}^{\pstar-1}
\qquad\text{weakly in }\Hhn.
\label{eq:radial-euler}
\end{equation}
Moreover, after a hyperbolic isometry, $u_{\lambda,p}$ is radial and strictly decreasing, and satisfies
\begin{equation}
u_{\lambda,p}(r)\asymp e^{-\alpha_{\lambda,p}r}
\quad(r\geq 0),
\qquad
-u_{\lambda,p}'(r)\asymp e^{-\alpha_{\lambda,p}r}
\quad(r\geq1),
\label{eq:dutta-sandeep-asymptotics}
\end{equation}
where
\begin{equation}
\alpha_{\lambda,p}^{p-1}
\bigl(n-1-(p-1)\alpha_{\lambda,p}\bigr)=\lambda,
\qquad
\alpha_{\lambda,p}\in
\left(\frac{n-1}{p},\frac{n-1}{p-1}\right).
\label{eq:dutta-sandeep-alpha-range}
\end{equation}
The implicit constants in \eqref{eq:dutta-sandeep-asymptotics} may depend on the extremal. Furthermore, $u_{\lambda,p}\in C^1([0,\infty))\cap C^\infty((0,\infty))$ with $u_{\lambda,p}'(0)=0$.
\end{proposition}

\begin{proof}
Attainment under the strict inequality $S_{\lambda,p}<\Sp$ follows from the construction in Dutta--Sandeep~\cite[proof of Theorem~6.3]{DuttaSandeep}. The Euler--Lagrange equation \eqref{eq:radial-euler} follows from the normalization $\|u_{\lambda,p}\|_{\pstar}=1$. Applying \cite[Theorem~1.1]{DuttaSandeep} to $S_{\lambda,p}^{1/(\pstar-p)}u_{\lambda,p}$ yields positivity, radial symmetry up to a hyperbolic isometry, strict radial monotonicity, the estimates \eqref{eq:dutta-sandeep-asymptotics}, \eqref{eq:dutta-sandeep-alpha-range}, and the asserted regularity.
\end{proof}

\begin{lemma}[Radial flux identity]
\label{lem:radial-weak-flux}
Let $u=u(r)$ be one of the positive radial regularized extremals from
Proposition~\ref{prop:regularized-extremals}. Set $S(r)=(\sinh r)^{n-1}$ and
$F(r)=-S(r)|u'(r)|^{p-2}u'(r)$. Then $F(0)=0$ and, for every $r>0$,
\[
F'(r)=S(r)\bigl(\lambda u(r)^{p-1}+S_{\lambda,p}u(r)^{\pstar-1}\bigr).
\]
In particular, $u'(r)<0$ for every $r>0$, and
\begin{equation}
F(r)=\int_0^r(\sinh t)^{n-1}
\bigl(\lambda u(t)^{p-1}+S_{\lambda,p}u(t)^{\pstar-1}\bigr)\,dt
\qquad(r\ge0).
\label{eq:radial-flux}
\end{equation}
\end{lemma}
\begin{proof}
By Proposition~\ref{prop:regularized-extremals}, $u$ is smooth on $(0,\infty)$ and $u'(0)=0$. Since $p\in I\subset(2,n)$, the map $s\mapsto |s|^{p-2}s$ is $C^1$. On every annulus away from the pole the radial formula $\Delta_{p,g}u=S^{-1}(S|u'|^{p-2}u')'=-F'/S$ therefore gives a continuous representative of $\Delta_{p,g}u$. Both sides of \eqref{eq:radial-euler} are continuous there, so their equality holds pointwise and gives the asserted formula for $F'$. Moreover, $F(r)\to0$ as $r\downarrow0$. Integrating $F'$ from the pole gives \eqref{eq:radial-flux}. Its integrand is positive for $t>0$, hence $F(r)>0$ and $u'(r)<0$ for $r>0$.
\end{proof}

\begin{proposition}[Regularization of a strict-gap sequence]
\label{prop:regularization-sequence}
Suppose that
\[
p_j\in I,\qquad p_j\uparrow\png,
\qquad
\SH{p_j}<\SN{p_j}
\quad(j\ge1).
\]
Then there exist $0<\lambda_j<\Lambda_{p_j}$ and normalized positive radial
extremals $u_j\coloneqq u_{\lambda_j,p_j}$ such that
\[
\Lambda_{p_j}-\lambda_j\longrightarrow0,
\qquad
S_{\lambda_j,p_j}-\SH{p_j}\longrightarrow0,
\qquad
S_{\lambda_j,p_j}<\SN{p_j},
\]
and, with $\mu_j=\Lambda_{p_j}-\lambda_j$, one has $0\le\mu_j\|u_j\|_{p_j}^{p_j}\le S_{\lambda_j,p_j}-\SH{p_j}\to0$. Consequently,
\begin{equation}
0\le Q_{p_j}(u_j)-\SH{p_j}\longrightarrow0.
\label{eq:endpoint-minimizing-family}
\end{equation}
\end{proposition}

\begin{proof}
Fix $j\ge1$. Since $\SH{p_j}<\SN{p_j}$, we have $\eta_j\coloneqq\min\big\{j^{-1},\frac{\SN{p_j}-\SH{p_j}}{2}\big\}>0$. By Lemma~\ref{lem:S-lambda-continuity}, $S_{\lambda,p_j}\downarrow\SH{p_j}$ as $\lambda\uparrow\Lambda_{p_j}$. Hence we may choose $0<\lambda_j<\Lambda_{p_j}$ such that
\[
0<\Lambda_{p_j}-\lambda_j<j^{-1},
\qquad
0\le S_{\lambda_j,p_j}-\SH{p_j}<\eta_j\le j^{-1}.
\]

By positivity of the regularized sharp constant and the choice of $\eta_j$, we have $0<S_{\lambda_j,p_j}<\SH{p_j}+\eta_j
\le\frac{\SH{p_j}+\SN{p_j}}{2}<\SN{p_j}$ and then Proposition~\ref{prop:regularized-extremals} provides a normalized positive radial extremal $u_j$. Thus $\Qlambda{\lambda_j}{p_j}(u_j)=S_{\lambda_j,p_j}$. Therefore
\[
\SH{p_j}\le Q_{p_j}(u_j)=\Qlambda{\lambda_j}{p_j}(u_j)-\mu_j\|u_j\|_{p_j}^{p_j}
=S_{\lambda_j,p_j}-\mu_j\|u_j\|_{p_j}^{p_j},
\]
which yields $0<\mu_j\|u_j\|_{p_j}^{p_j}\le S_{\lambda_j,p_j}-\SH{p_j}<j^{-1}$, and then
\eqref{eq:endpoint-minimizing-family} follows. In particular $\SH{p_j}\le Q_{p_j}(u_j)\le S_{\lambda_j,p_j}<\SN{p_j}$ for all $j\ge1$.
\end{proof}

\subsection{Ground-state representation and uniform critical tails}
\label{subsec:ground-state}

For a radial regularized extremal $u_j$, set\begin{equation}
a_j=\frac{n-1}{p_j},
\qquad
f_j(r)=e^{a_jr}u_j(r),
\qquad
h(r)=e^{-(n-1)r}(\sinh r)^{n-1}=\Big(\frac{1-e^{-2r}}{2}\Big)^{n-1}.\label{eq:ground-state-definitions}
\end{equation}

Then,
\begin{equation}\label{eq:ground-state-bounds}
0<\Big(\frac{1-e^{-2}}{2}\Big)^{n-1}=h(1)\le h(r)\le\frac{1}{2^{n-1}};\,(r\ge1),
\qquad
0\le h'(r)<\frac{(n-1)}{2^{n-2}}e^{-2r};\,(r\ge0).
\end{equation}

For $p\in I$, put $\alpha_p=(n-1)/p$ and let $h$ be as in \eqref{eq:ground-state-definitions}. For every real-valued locally absolutely continuous function $f$ on $(0,\infty)$, define
\[
\mathcal E_p(f)\coloneqq
\omega_{n-1}\int_0^\infty h(r)\mathfrak D_p(-\alpha_p f,f')\,dr
+\omega_{n-1}\alpha_p^{p-1}\int_0^\infty h'(r)|f|^p\,dr,
\]
where the Bregman kernel $\mathfrak D_p(\cdot,\cdot)$ is defined as
\begin{equation}
\mathfrak D_p(\xi,\eta)\coloneqq
|\xi+\eta|^p-|\xi|^p-p|\xi|^{p-2}\xi\cdot\eta.
\label{eq:bregman-kernel-def}
\end{equation}

Both integrands in $\mathcal{E}_p(\cdot)$ are nonnegative by \eqref{eq:bregman-lower} and \eqref{eq:ground-state-bounds}, so $\mathcal E_p(f)$ is well defined with values in $[0,\infty]$.

\begin{lemma}[Endpoint radial ground-state identity]
\label{lem:ground-state-identity}
Let $p\in I$ and $p_0=\png$. The Bregman kernel satisfies
\begin{align}
\mathfrak D_p(\xi,\eta)
&\le C_n(|\xi|+|\eta|)^{p-2}|\eta|^2,
\label{eq:bregman-upper}\\
\mathfrak D_p(\xi,\eta)
&\ge c_n|\eta|^p,
\label{eq:bregman-lower}\\
\mathfrak D_p(\xi,\eta)
&\ge \widetilde c_n(|\xi|+|\eta|)^{p-2}|\eta|^2,
\label{eq:bregman-quadratic-lower}
\end{align}
where one may take
\[
C_n=\frac{p_0(p_0-1)}2,\qquad c_n=2^{2-p_0},\qquad
\widetilde c_n=7p_0\,2^{-3-p_0}3^{2-p_0}.
\]
Consequently, with $C=h(1)\omega_{n-1}\min\{c_n,\widetilde c_n\}$, every such $f$ satisfies
\begin{align}
\mathcal E_p(f)&\ge C\int_1^\infty |f'|^p\,dr,
\label{eq:ground-state-coercive-bound}\\
\mathcal E_p(f)&\ge C\int_1^\infty
(\alpha_p|f|+|f'|)^{p-2}|f'|^2\,dr.
\label{eq:ground-state-quadratic-coercive-bound}
\end{align}
If $u(r)=e^{-\alpha_p r}f(r)$ belongs to $W^{1,p}(\Hhn)$ and
$h(r)|f(r)|^p\to0$ both as $r\downarrow0$ and as $r\to\infty$, then
\begin{equation}
\Qp(u)=\mathcal E_p(f).
\label{eq:ground-state-radial-identity}
\end{equation}
\end{lemma}

\begin{proof}
Set $A_p(z)=|z|^{p-2}z$. Since $p>2$, $A_p$ is $C^1$ with
$DA_p(0)=0$. The fundamental theorem of calculus gives
\begin{align}
\mathfrak D_p(\xi,\eta)
&=p\int_0^1\bigl(A_p(\xi+t\eta)-A_p(\xi)\bigr)\cdot\eta\,dt,
\label{eq:bregman-integral-representation}\\
&=p\int_0^1(1-t)\,\eta^T DA_p(\xi+t\eta)\eta\,dt.
\label{eq:bregman-integral}
\end{align}

For $z\ne0$, $DA_p(z)=|z|^{p-2}I+(p-2)|z|^{p-4}z\otimes z$. Hence for a vector $\eta$, one has
\[
|z|^{p-2}|\eta|^2
\le\eta^T DA_p(z)\eta
\le(p-1)|z|^{p-2}|\eta|^2.
\]

This inequality also holds at $z=0$. Using the upper bound in \eqref{eq:bregman-integral} gives \eqref{eq:bregman-upper} with coefficient $p(p-1)/2\le C_n$, since $2<p\le p_0$.

Next we use a uniform monotonicity inequality
\[
(A_p(x)-A_p(y))\cdot(x-y)\ge 2^{2-p}|x-y|^p,
\]
which follows by writing $r=|x|$, $s=|y|$, and $t=x\cdot y$. For fixed $r,s$, the difference between the two sides of the inequality is $F(t)=r^p+s^p-(r^{p-2}+s^{p-2})t-2^{2-p}(r^2+s^2-2t)^{p/2}$, where $-rs\le t\le rs$. Since $p>2$, the map $z\mapsto z^{p/2}$ is convex on $[0,\infty)$, so $F$ is concave. Assume $r\ge s$ by symmetry. At $t=rs$, superadditivity of $z\mapsto z^{p-1}$ gives $r^{p-1}-s^{p-1}\ge(r-s)^{p-1}$, and hence $F(rs)\ge (1-2^{2-p})(r-s)^p\ge0$. At $t=-rs$, convexity gives $r^{p-1}+s^{p-1}\ge 2^{2-p}(r+s)^{p-1}$, so $F(-rs)\ge0$. Thus $F(t)\ge0$ throughout $[-rs,rs]$, which proves the desired inequality.

Applying this uniform monotonicity inequality with $x=\xi+t\eta$ and $y=\xi$ in \eqref{eq:bregman-integral-representation} yields
\[
\mathfrak D_p(\xi,\eta)\ge
p\,2^{2-p}|\eta|^p\int_0^1t^{p-1}\,dt
=2^{2-p}|\eta|^p\ge c_n|\eta|^p.
\]

If $|\eta|\ge2|\xi|$, then $|\xi|+|\eta|\le3|\eta|/2$, so the preceding bound gives
\[
\mathfrak D_p(\xi,\eta)\ge
3^{2-p}(|\xi|+|\eta|)^{p-2}|\eta|^2.
\]

If $|\eta|<2|\xi|$, then for $0\le t\le1/4$,
$|\xi+t\eta|\ge|\xi|/2\ge(|\xi|+|\eta|)/6$. Restricting
\eqref{eq:bregman-integral} to this interval and using
$\int_0^{1/4}(1-t)\,dt=7/32$ gives
\[
\mathfrak D_p(\xi,\eta)\ge
\frac{7p}{32}6^{2-p}(|\xi|+|\eta|)^{p-2}|\eta|^2.
\]
For $2<p\le p_0<3$, one has
$(7p/32)6^{2-p}\le 3^{2-p}$, since $7p/2^{p+3}<1$.
Moreover, $p\mapsto p6^{2-p}$ is decreasing on this interval.
Thus both bounds imply \eqref{eq:bregman-quadratic-lower} with
$\widetilde c_n=(7p_0/32)6^{2-p_0}$, as claimed.

In the definition of $\mathcal E_p(f)$, we discard the nonnegative second integral and use $h(r)\ge h(1)$ on the first integral over $[1,\infty)$. Now applying \eqref{eq:bregman-lower} and \eqref{eq:bregman-quadratic-lower} with $\xi=-\alpha_p f$ and $\eta=f'$ gives \eqref{eq:ground-state-coercive-bound} and \eqref{eq:ground-state-quadratic-coercive-bound}.

To prove \eqref{eq:ground-state-radial-identity}, use $p\alpha_p=n-1$ and $\Lambda_p=\alpha_p^p$ to obtain
\begin{equation}
|u'|^p(\sinh r)^{n-1}=h(r)|f'-\alpha_p f|^p,\qquad
\Lambda_p|u|^p(\sinh r)^{n-1}=\alpha_p^p h(r)|f|^p
\label{eq:ground-state-energy-transform}
\end{equation}
almost everywhere. By \eqref{eq:radial-change-of-variable},
\begin{equation}
\Qp(u)=\omega_{n-1}\int_0^\infty
h(r)\bigl(|f'-\alpha_p f|^p-\alpha_p^p|f|^p\bigr)\,dr.
\label{eq:ground-state-energy-representation}
\end{equation}

The chain rule for $|f|^p$ and \eqref{eq:bregman-kernel-def} give
\begin{equation}
|f'-\alpha_p f|^p-\alpha_p^p|f|^p
=\mathfrak D_p(-\alpha_p f,f')-\alpha_p^{p-1}(|f|^p)'.
\label{eq:ground-state-bregman-decomposition}
\end{equation}

Multiplying \eqref{eq:ground-state-bregman-decomposition} by $h$ and integrating by parts on $[\delta,R]$ gives
\[
\begin{aligned}
\int_\delta^R h\bigl(|f'-\alpha_p f|^p-\alpha_p^p|f|^p\bigr)\,dr
=\int_\delta^R h\,\mathfrak D_p(-\alpha_p f,f')\,dr
+\alpha_p^{p-1}\int_\delta^R h'|f|^p\,dr-\alpha_p^{p-1}\bigl[h|f|^p\bigr]_\delta^R.
\end{aligned}
\]
The left-hand integrand is absolutely integrable by
\eqref{eq:ground-state-energy-transform} and $u\in W^{1,p}(\Hhn)$.
The boundary term tends to zero by hypothesis. Letting
$\delta\downarrow0$ and $R\to\infty$, monotone convergence in the
two nonnegative integrals gives \eqref{eq:ground-state-radial-identity}.
\end{proof}

\begin{remark}\label{rem:coercive-estimates-for-u_j}
For the regularized extremals in Proposition~\ref{prop:regularization-sequence}, take $p=p_j$ and $f=f_j=e^{a_jr}u_j$, so that $\alpha_{p_j}=a_j$. Each $u_j$ belongs to $W^{1,p_j}(\Hhn)$ by the Poincar\'e inequality. At the pole, $f_j$ is bounded and $h(0)=0$. At infinity, \eqref{eq:dutta-sandeep-asymptotics} and \eqref{eq:dutta-sandeep-alpha-range} give $f_j(r)=O(e^{-(\alpha_{\lambda_j,p_j}-a_j)r})\to0$, while $h$ is bounded. Thus \eqref{eq:ground-state-radial-identity} gives $Q_{p_j}(u_j)=\mathcal E_{p_j}(f_j)$, and the two coercive estimates \eqref{eq:ground-state-coercive-bound}, \eqref{eq:ground-state-quadratic-coercive-bound} for $f_j$ with the same $C$ for every $j$.
\end{remark}

\begin{lemma}[Uniform critical-mass tail]
\label{lem:uniform-critical-tail}
There exist constants ${C_n },M_n,\kappa_n>0$, independent of $j$, such that
\begin{equation*}
\int_{\{r\ge R\}}u_j^{p_j^\star}\,dV_g
\le
{C_n }(1+R)^{M_n}e^{-\kappa_nR}
\qquad(R\ge1).
\end{equation*}
Hence
\[
\lim_{R\to\infty}
\sup_j\int_{\{r\ge R\}}u_j^{p_j^\star}\,dV_g=0.
\]
\end{lemma}

\begin{proof}
Remark \ref{rem:coercive-estimates-for-u_j} shows $Q_{p_j}(u_j)=\mathcal{E}_{p_j}(f_j)$ is nonnegative and controls the derivative $f_j'$. Moreover, Lemma \ref{prop:regularization-sequence} gives $Q_{p_j}(u_j)\le S_{\lambda_j,p_j}<\SN{p_j}$. Since, by Lemma \ref{lem:euclidean-continuity}, $p\mapsto\SN{p}$ is continuous on the compact interval $I$, there is $K_n>0$, independent of $j$ such that $K_n\coloneqq \sup_{p\in I}\SN{p}^{1/p}<\infty$.

Therefore, \[
\|f_j'\|_{L^{p_j}(1,\infty)}\lesssim Q_{p_j}(u_j)^{1/{p_j}}\le K_n.
\]

Because $u_j$ is decreasing,
\[
\omega_{n-1}u_j(1)^{p_j^\star}
\int_0^1(\sinh r)^{n-1}\,dr\le\|u_j\|_{p_j^\star}^{p_j^\star}=1.
\]
so $\sup_j f_j(1)<\infty$. H\"older's inequality gives, for $r\ge1$,
\[
|f_j(r)|
\le f_j(1)+(r-1)^{1/p_j'}\|f_j'\|_{L^{p_j}(1,\infty)}.
\]

Since $1/p_j'\le1$ on $I$ and $(r-1)^{1/p_j'}\le1+r$ for $r\ge1$, we may enlarge $K_n$ to be large enough that uniformly in $j$,
\begin{equation}
f_j(r)\le K_n(1+r),
\qquad r\ge1.
\label{eq:uniform-f-polynomial}
\end{equation}

Put
\[
M_n\coloneqq \sup_{p\in I}p^\star<\infty,
\qquad
\kappa_n\coloneqq \inf_{p\in I}\frac{p(n-1)}{n-p}>0.
\]

Also
\[
u_j(r)^{p_j^\star}(\sinh r)^{n-1}
=h(r)e^{-\kappa_jr}f_j(r)^{p_j^\star},
\qquad
\kappa_j\coloneqq \frac{p_j(n-1)}{n-p_j}.
\]

Using $h(r)\le2^{-(n-1)}$, \eqref{eq:uniform-f-polynomial}, and
$p_j^\star\le M_n$,
\begin{equation*}
\int_{\{r\ge R\}}u_j^{p_j^\star}\,dV_g
\le
\omega_{n-1}2^{-(n-1)}K_n^{M_n}
\int_R^\infty(1+r)^{M_n}e^{-\kappa_nr}\,dr\le {C_n }(1+R)^{M_n}e^{-\kappa_nR},
\end{equation*}
where one may take
\[
{C_n }\coloneqq \omega_{n-1}2^{-(n-1)}K_n^{M_n}
\int_0^\infty(1+s)^{M_n}e^{-\kappa_ns}\,ds.
\]

This proves the stated bound and the uniform tail convergence.
\end{proof}

\section{Exact rescaling and Pohozaev balance}
\label{sec:step2}

Let $p\in I$, $0<\lambda<\Lambda_p$, and let $u=u_{\lambda,p}$ be a normalized positive radial extremal as in Proposition~\ref{prop:regularized-extremals}. For a scale $\varepsilon>0$ put
\begin{equation}
w_\varepsilon(r)
\coloneqq S_{\lambda,p}^{1/(\pstar-p)}
\varepsilon^{(n-p)/p}u(\varepsilon r),\quad\text{and}\quad
A_\varepsilon(r)
\coloneqq\left(\frac{\sinh(\varepsilon r)}{\varepsilon r}\right)^{n-1}\quad(r>0).
\label{eq:A-epsilon}
\end{equation}

We use the continuous extension $A_\varepsilon(0)=1$.

\begin{lemma}[Exact rescaled equation]
The radial profile $w_\varepsilon$ satisfies, for every $r>0$,
\begin{equation}
-\frac1{r^{n-1}A_\varepsilon}
\frac{d}{dr}
\left(r^{n-1}A_\varepsilon|w_\varepsilon'|^{p-2}w_\varepsilon'\right)
-\varepsilon^p\lambda w_\varepsilon^{p-1}
=w_\varepsilon^{\pstar-1}.
\label{eq:exact-rescaled-equation}
\end{equation}
\end{lemma}

\begin{proof}
With $s=\varepsilon r$, \eqref{eq:A-epsilon} gives
\[
u(\varepsilon r)=S_{\lambda,p}^{-1/(\pstar-p)}
\varepsilon^{-(n-p)/p}w_\varepsilon(r),
\qquad
u'(\varepsilon r)=S_{\lambda,p}^{-1/(\pstar-p)}
\varepsilon^{-n/p}w_\varepsilon'(r),
\]
and $(\sinh(\varepsilon r))^{n-1}=\varepsilon^{n-1}r^{n-1}A_\varepsilon(r)$. Consequently,
\[
-r^{n-1}A_\varepsilon(r)|w_\varepsilon'|^{p-2}w_\varepsilon'
=S_{\lambda,p}^{(p-1)/(\pstar-p)}\varepsilon^{-(n-p)/p}F(\varepsilon r).
\]

Differentiate for $r>0$ and insert $F'(\varepsilon r)$ from Lemma~\ref{lem:radial-weak-flux}. Using $(n-p)(\pstar-p)/p=p$, the derivative of the right-hand side is $r^{n-1}A_\varepsilon(r)\bigl(\varepsilon^p\lambda w_\varepsilon^{p-1}+w_\varepsilon^{\pstar-1}\bigr)$. Division by $r^{n-1}A_\varepsilon(r)$ yields \eqref{eq:exact-rescaled-equation}.
\end{proof}

\begin{lemma}[Rescaled volume coefficient]
\label{lem:coefficient-inequalities}
For every fixed $R>0$,
\[
A_\varepsilon(r)-1
=\frac{n-1}{6}\varepsilon^2r^2+O_R(\varepsilon^4r^4)
\]
as $\varepsilon\downarrow0$, uniformly for $0\le r\le R$. Moreover, $A_\varepsilon\ge1$, and there is
$C_n>0$ such that
\begin{equation}
0\le A_\varepsilon(r)-1\le C_n\varepsilon^2r^2,
\qquad 0\le r\le\varepsilon^{-1}.
\label{eq:inner-weight-bound}
\end{equation}
\end{lemma}

\begin{proof}
The expansion follows from
\[
\frac{\sinh t}{t}=1+\frac{t^2}{6}+O(t^4)
\qquad(t\to0)
\]
with $t=\varepsilon r$. Since $\sinh t\ge t$ for $t\ge0$ and $t^{-2}((\sinh t/t)^{n-1}-1)$ extends continuously to $[0,1]$, \eqref{eq:inner-weight-bound} follows.
\end{proof}

\begin{lemma}[Adapted Pohozaev balance]
\label{lem:rescaled-pohozaev}
Define
\begin{align*}
P_\varepsilon\coloneqq\varepsilon^p\lambda\int_{\Rn}A_\varepsilon w_\varepsilon^p\,dx,\quad\Delta G_\varepsilon\coloneqq\int_{\Rn}(A_\varepsilon-1)|\nabla w_\varepsilon|^p\,dx,\quad\Delta M_\varepsilon\coloneqq\int_{\Rn}(A_\varepsilon-1)w_\varepsilon^{\pstar}\,dx.
\end{align*}
Set
\begin{equation}
m_\varepsilon(r)\coloneqq r^{n-1}A_\varepsilon(r),
\qquad
\xi_\varepsilon(r)\coloneqq
\frac{n\displaystyle\int_0^r m_\varepsilon(s)\,ds}{m_\varepsilon(r)}
\quad(r>0),
\qquad \xi_\varepsilon(0)\coloneqq0,
\label{eq:adapted-pohozaev-multiplier}
\end{equation}
and, for $t>0$, set
\begin{equation}
X_n(t)\coloneqq
\frac{n\displaystyle\int_0^t(\sinh s)^{n-1}\,ds}{(\sinh t)^{n-1}},
\qquad
\mathcal{K}_n(t)\coloneqq
\left(\frac{\sinh t}{t}\right)^{n-1}X_n'(t)-1.
\label{eq:adapted-pohozaev-kernel}
\end{equation}
Then
\begin{equation}
P_\varepsilon
=\int_{\Rn}A_\varepsilon(r)
\bigl(1-\xi_\varepsilon'(r)\bigr)|\nabla w_\varepsilon|^p\,dx,
\label{eq:adapted-pohozaev-balance}
\end{equation}
and consequently the following exact balance holds:
\begin{equation}
\Delta G_\varepsilon-P_\varepsilon-\theta_p\Delta M_\varepsilon
=
\int_{\Rn}\mathcal{K}_n(\varepsilon r)|\nabla w_\varepsilon|^p\,dx
-\theta_p\Delta M_\varepsilon.
\label{eq:balanced-energy-defect}
\end{equation}
\end{lemma}

\begin{proof}
We derive the weighted Pohozaev identity \eqref{eq:balanced-energy-defect} directly from \eqref{eq:exact-rescaled-equation} using the radial multiplier $\xi_\varepsilon$ in \eqref{eq:adapted-pohozaev-multiplier}. For a similar balance with compactly supported multipliers, see the local Pucci--Serrin identity in \cite[Theorem~6, Eq.~(19)]{DegiovanniMusestiSquassina2003}. Since $\xi_\varepsilon$ is not compactly supported, we integrate on $[\delta,R]$ and verify that the boundary terms vanish as $\delta\downarrow0$ and $R\to\infty$.

Direct differentiation of \eqref{eq:adapted-pohozaev-multiplier} gives
\begin{equation}
\xi_\varepsilon'
+\frac{m_\varepsilon'}{m_\varepsilon}\xi_\varepsilon=n,
\qquad
\xi_\varepsilon(r)=\varepsilon^{-1}X_n(\varepsilon r),
\qquad
\xi_\varepsilon'(r)=X_n'(\varepsilon r).
\label{eq:adapted-pohozaev-divergence}
\end{equation}

For fixed $\varepsilon$, write $w=w_\varepsilon$ and $m=m_\varepsilon$. By \eqref{eq:A-epsilon} and Proposition~\ref{prop:regularized-extremals}, we have $\int_0^\infty m\bigl(|w'|^p+w^p+w^{\pstar}\bigr)\,dr<\infty$.

Since $u$ attains $S_{\lambda,p}$ and $\|u\|_{\pstar}=1$, we have $\Qlambda{\lambda}{p}(u)=S_{\lambda,p}$. Changing variables $s=\varepsilon r$ in \eqref{eq:A-epsilon} therefore gives
\[
\begin{aligned}
\int_{\Rn}A_\varepsilon|\nabla w_\varepsilon|^p\,dx-P_\varepsilon
&=S_{\lambda,p}^{p/(\pstar-p)}\Qlambda{\lambda}{p}(u)
 =S_{\lambda,p}^{\pstar/(\pstar-p)},\\
\int_{\Rn}A_\varepsilon w_\varepsilon^{\pstar}\,dx
&=S_{\lambda,p}^{\pstar/(\pstar-p)}\|u\|_{\pstar}^{\pstar}
 =S_{\lambda,p}^{\pstar/(\pstar-p)}.
\end{aligned}
\]

Equating the two expressions yields
\begin{equation}
\int_{\Rn}A_\varepsilon|\nabla w_\varepsilon|^p\,dx
=P_\varepsilon+\int_{\Rn}A_\varepsilon w_\varepsilon^{\pstar}\,dx.
\label{eq:adapted-Nehari-identity}
\end{equation}

For the Pohozaev calculation, set $q=|w'|^{p-2}w'$. Since $w$ is smooth and $w'<0$ on $(0,\infty)$, direct differentiation gives $-q'=(|w'|^{p-1})',\,q'w'=\frac{p-1}{p}(|w'|^p)'$ there. In terms of $q$, \eqref{eq:exact-rescaled-equation} now reads
\[
q'+\frac{m_\varepsilon'}{m_\varepsilon}q
+\varepsilon^p\lambda w^{p-1}+w^{\pstar-1}=0
\qquad\text{on }(0,\infty).
\]

Multiply this pointwise equation by $\xi_\varepsilon w'$ and integrate against $m_\varepsilon(r)\,dr$ on $[\delta,R]$. Integration by parts gives
\begin{equation}
\begin{aligned}
0=\left[\xi_\varepsilon m_\varepsilon
\left(\frac{p-1}{p}|w'|^p
+\frac{\varepsilon^p\lambda}{p}w^p
+\frac1{\pstar}w^{\pstar}\right)\right]_\delta^R&+\int_\delta^R
\left(m_\varepsilon'\xi_\varepsilon
-\frac{p-1}{p}(m_\varepsilon\xi_\varepsilon)'\right)|w'|^p\,dr\\
&-\int_\delta^R(m_\varepsilon\xi_\varepsilon)'
\left(\frac{\varepsilon^p\lambda}{p}w^p
+\frac1{\pstar}w^{\pstar}\right)\,dr.
\end{aligned}
\label{eq:adapted-pohozaev-integration-by-parts-aux}
\end{equation}

Above, the term containing $q'w'$ is integrated using $q'w'=\frac{p-1}{p}(|w'|^p)'$, while the two nonlinear terms are the derivatives of $\varepsilon^p\lambda w^p/p$ and $w^{\pstar}/\pstar$. Notice by \eqref{eq:adapted-pohozaev-divergence}, we have $(m_\varepsilon\xi_\varepsilon)'=nm_\varepsilon$, and $m_\varepsilon'\xi_\varepsilon-\frac{p-1}{p}(m_\varepsilon\xi_\varepsilon)'=\frac{m_\varepsilon}{p}\bigl(n-p\xi_\varepsilon'\bigr)$. Hence \eqref{eq:adapted-pohozaev-integration-by-parts-aux} becomes
\begin{equation}
\begin{aligned}
0=\lim_{\substack{\delta\downarrow0\\ R\to\infty}}\left[\int_\delta^R
\frac{m_\varepsilon}{p}\bigl(n-p\xi_\varepsilon'\bigr)|w'|^p\,dr-\int_\delta^R nm_\varepsilon
\left(\frac{\varepsilon^p\lambda}{p}w^p
+\frac1{\pstar}w^{\pstar}\right)\,dr\right].
\end{aligned}
\label{eq:adapted-pohozaev-integration-by-parts}
\end{equation}

The boundary term in \eqref{eq:adapted-pohozaev-integration-by-parts-aux} vanishes as $\delta\downarrow0$ and $R\to\infty$. Indeed, $\xi_\varepsilon(r)\asymp r$ and $m_\varepsilon(r)\asymp r^{n-1}$ at the origin, while $w$ is bounded and $w'(0)=0$. At infinity, $X_n(t)\to n/(n-1)$, so $\xi_\varepsilon$ is bounded for each fixed $\varepsilon$; the decay in \eqref{eq:dutta-sandeep-asymptotics} and the strict inequality $p\alpha_{\lambda,p}>n-1$ from \eqref{eq:dutta-sandeep-alpha-range} make the boundary terms vanish.

Now \eqref{eq:adapted-pohozaev-divergence} gives $\xi_\varepsilon'(r)=n-(n-1)\coth(\varepsilon r)X_n(\varepsilon r)$. Since $(\sinh t)^{n-1}=t^{n-1}(1+O(t^2))$ as $t\downarrow0$, integration gives $n\int_0^t(\sinh s)^{n-1}\,ds=t^n(1+O(t^2))$. Hence \eqref{eq:adapted-pohozaev-kernel} gives $X_n(t)=t(1+O(t^2))$. As $t\coth t\to1$, we obtain $\coth t\,X_n(t)\to1$ and thus $\xi_\varepsilon'(r)\to1$ as $r\downarrow0$. At infinity, $X_n(t)\to n/(n-1)$ and $\coth t\to1$, so $\xi_\varepsilon'(r)\to0$. Hence $\xi_\varepsilon'$ is bounded. Thus both integrals in \eqref{eq:adapted-pohozaev-integration-by-parts} converge absolutely as $\int_0^\infty m_\varepsilon\bigl(|w'|^p+w^p+w^{\pstar}\bigr)\,dr<\infty$.

Therefore, passing to the limits in \eqref{eq:adapted-pohozaev-integration-by-parts}, multiplying by $p\omega_{n-1}$, and using $p/\pstar=\theta_p$, gives
\begin{equation}
\int_{\Rn}A_\varepsilon
\bigl(n-p\xi_\varepsilon'\bigr)|\nabla w_\varepsilon|^p\,dx
=nP_\varepsilon
+n\theta_p\int_{\Rn}A_\varepsilon w_\varepsilon^{\pstar}\,dx.
\label{eq:constant-divergence-pohozaev}
\end{equation}

Since $n\theta_p=n-p$, combining \eqref{eq:constant-divergence-pohozaev} with \eqref{eq:adapted-Nehari-identity} yields $\int_{\Rn}A_\varepsilon\xi_\varepsilon'|\nabla w_\varepsilon|^p\,dx=\int_{\Rn}A_\varepsilon w_\varepsilon^{\pstar}\,dx$. Subtracting this identity from \eqref{eq:adapted-Nehari-identity} proves \eqref{eq:adapted-pohozaev-balance}. Finally, \eqref{eq:adapted-pohozaev-divergence} and \eqref{eq:adapted-pohozaev-kernel} show that $A_\varepsilon(r)\xi_\varepsilon'(r)-1=\mathcal{K}_n(\varepsilon r)$. Subtracting \eqref{eq:adapted-pohozaev-balance} from the definition of $\Delta G_\varepsilon$ proves \eqref{eq:balanced-energy-defect}.\end{proof}

\begin{lemma}[Positivity of the adapted Pohozaev coefficient]
\label{lem:adapted-kernel-positivity}
Let $n\ge4$, and let $\mathcal{K}_n$ be defined by
\eqref{eq:adapted-pohozaev-kernel}. Then
\begin{equation}
\mathcal{K}_n(t)>0\qquad(t>0),
\label{eq:adapted-kernel-positive}
\end{equation}
and $\mathcal{K}_n$ extends continuously to $t=0$ with $\mathcal{K}_n(0)=0$.
Moreover,
\begin{equation}
\mathcal{K}_n(t)=\frac{(n-1)(n-4)}{6(n+2)}t^2+O(t^4)
\qquad(t\to0).
\label{eq:adapted-kernel-expansion}
\end{equation}
\end{lemma}

\begin{proof}
Put $m=n-1$, $S(t)=(\sinh t)^m$, and
$V(t)=\int_0^tS(s)\,ds$. Define $C(t)\coloneqq S(t)-m\coth t\,V(t)$. Then
\[
X_n'(t)=\frac{nC(t)}{S(t)},
\qquad
\mathcal{K}_n(t)=\frac{nC(t)-t^m}{t^m},
\qquad
C'(t)=\frac{mV(t)}{\sinh^2t}.
\]

With
$H(t)\coloneqq nV(t)-t^{n-2}\sinh^2t$, this gives
\begin{equation}
\bigl(nC(t)-t^m\bigr)'
=\frac{mH(t)}{\sinh^2t}.
\label{eq:adapted-kernel-primitive}
\end{equation}

Writing $x=\sinh t/t>1$ and $y=t\coth t$, direct differentiation yields \[H'(t)=t^{n-3}\sinh^2t(nx^{n-3}-(n-2)-2y).\] 

For $t>0$, the power series $2\sinh^2t-t\sinh t-t^2\cosh t=\sum_{k=3}^{\infty}\frac{4^k-4k^2}{(2k)!}t^{2k}>0$ shows that $y<2x-1$. Since $n\ge4$ and $x>1$, it follows that \begin{align*}
nx^{n-3}-(n-2)-2y
&>n(x^{n-3}-1)-4(x-1)\\
&\ge\bigl(n(n-3)-4\bigr)(x-1)
=(n-4)(n+1)(x-1)\ge0.
\end{align*}

Thus $H'(t)>0$. Since $H(t)\to0$ as $t\downarrow0$, we have $H(t)>0$ for every $t>0$. Also $nC(t)-t^m\to0$ as $t\downarrow0$, so \eqref{eq:adapted-kernel-primitive} gives $nC(t)-t^m>0$ for $t>0$. This proves \eqref{eq:adapted-kernel-positive}.

Finally, Taylor expansion in \eqref{eq:adapted-pohozaev-kernel} gives
\[
X_n'(t)=1-\frac{n-1}{n+2}t^2+O(t^4),
\quad
\left(\frac{\sinh t}{t}\right)^{n-1}
=1+\frac{n-1}{6}t^2+O(t^4),\qquad(t\to0).
\]

Substitution in the definition of $\mathcal{K}_n(t)$ gives \eqref{eq:adapted-kernel-expansion} and the continuous extension at $0$.
\end{proof}

\section{The blowup alternatives}
\label{sec:step3}

Assume, for contradiction, that there exists a strict-gap sequence
\[
p_j\uparrow\png,
\qquad
\SH{p_j}<\SN{p_j}.
\]

After discarding finitely many terms, we may assume $p_j\in I$ and choose $\lambda_j,u_j$ as in Proposition \ref{prop:regularization-sequence}. The sequence is normalized by
$\|u_j\|_{p_j^\star}=1$ and satisfies
\[
0\le Q_{p_j}(u_j)\le S_{\lambda_j,p_j}<\SN{p_j},
\qquad
\Lambda_{p_j}-\lambda_j\longrightarrow0.
\]

Since the hyperbolic pole is denoted by $o$, we write $u_j(o)$ for the value of the radial extremal at the pole; in radial coordinates this is the same value denoted by $u_j(0)$. 

Proposition \ref{prop:regularized-extremals} allows us to make the following isometric normalization: for each $j$, choose a hyperbolic isometry $\Phi_j$ such that $v_j\coloneqq u_j\circ\Phi_j^{-1}$ is radial and strictly decreasing about the fixed pole $o$, and then relabel $v_j$ as $u_j$. Since hyperbolic isometries preserve $dV_g$, $|\nabla_g u|$, the $L^{p_j^\star}$ norm, and the endpoint energy $Q_{p_j}$, this replacement changes none of the variational quantities. Thus drift of a concentration center to infinity is removed by this recentering. Moreover, Lemma \ref{lem:uniform-critical-tail} gives the uniform tightness
\[
\lim_{R\to\infty}
\sup_j
\int_{\mathbb H^n\setminus B_R^g(o)}u_j^{p_j^\star}\,dV_g=0,
\]
so no positive amount of normalized critical mass can escape through $r\to\infty$. Consequently the only remaining alternatives are the two possibilities for the peak values: either $(u_j(o))$ is bounded, in which case Lemma \ref{lem:finite-scale-alternative} applies, or, after passage to a subsequence, $u_j(o)\to\infty$, in which case Lemma \ref{lem:concentrating-scale-profile} gives the concentrating scale $\varepsilon_j\to0$. These two cases are exhaustive.

\subsection{The finite-scale branch}
\begin{lemma}[Finite-scale alternative]
\label{lem:finite-scale-alternative}
Suppose that the sequence $u_j$ does not concentrate, in the sense that $\sup_j u_j(o)<\infty$. Then, after passage to a subsequence, there exists a nonzero radial $u_\ast $ with
\[
u_j\longrightarrow u_\ast 
\quad\text{in }C^1(B_R^g(o))
\quad\text{for every }R>0,\quad\text{
and}\quad
\|u_\ast \|_{\png^\star}=1.
\]
Furthermore, there are compactly supported radial truncations $u_{\ast,R}$ with
\[
\|u_{\ast,R}\|_{\png^\star}\longrightarrow 1,
\qquad
Q_{\png}(u_{\ast,R})\longrightarrow  S_{\png}.
\]
\end{lemma}

\begin{proof}
Set $p_0=\png$. By assumption, there is $C_0>0$ such that
\[
0<u_j(r)\le u_j(0)\le C_0,
\qquad r\ge0.
\]

Fix $R>0$. By \eqref{eq:radial-flux},
\begin{equation*}
F_j(r)
=\int_0^r(\sinh t)^{n-1}
\bigl(\lambda_j u_j(t)^{p_j-1}+S_{\lambda_j,p_j}u_j(t)^{p_j^\star-1}\bigr)\,dt.
\end{equation*}
where $F_j(r)=-(\sinh r)^{n-1}|u_j'(r)|^{p_j-2}u_j'(r)$. The right-hand side is bounded on $[0,R]$, uniformly in $j$, since $u_j\le C_0$, $p_j\in I$, and $\lambda_j,S_{\lambda_j,p_j}$ are uniformly bounded. Since $u_j$ is decreasing, $u_j'\le0$, so
\[
(\sinh r)^{n-1}|u_j'(r)|^{p_j-1}
\le C_R\int_0^r(\sinh t)^{n-1}\,dt
\le C_Rr^n,
\qquad 0\le r\le R,
\]
where $r\le\sinh r\le \frac{\sinh R}{R}r$ on $[0,R]$. Then
\[
|u_j'(r)|\le C_Rr^{1/(p_j-1)}\le C_R,
\qquad 0\le r\le R.
\]

The derivative bound gives $|u_j(r)-u_j(s)|\le C_R|r-s|$ for $r,s\in[0,R]$. Now differentiating $F_j(r)/(\sinh r)^{n-1}=|u_j'(r)|^{p_j-1}$ for $r>0$ gives
\begin{align*}
\frac{d}{dr}|u_j'(r)|^{p_j-1}
=\lambda_j u_j^{p_j-1}+S_{\lambda_j,p_j}u_j^{p_j^\star-1}-(n-1)\coth r\,|u_j'(r)|^{p_j-1}.
\end{align*}

Invoking the preceding pointwise bounds on $u_j$ and $u_j'$, we deduce that
\[
\left|\frac{d}{dr}|u_j'(r)|^{p_j-1}\right|
\leq C_R(1+r\coth r)\leq C_R
\]
for every $r\in(0,R]$, uniformly in $j$. Since $u_j'(0)=0$, it follows that
\begin{equation}\label{eq:radial-flux-lipschitz}
\left||u_j'(r)|^{p_j-1}-|u_j'(s)|^{p_j-1}\right|
\leq C_R|r-s|,
\qquad r,s\in[0,R].
\end{equation}

Since $u_j'\leq 0$ and $p_j>2$, the subadditivity of the map
$t\mapsto t^{1/(p_j-1)}$ on $[0,\infty)$, together with \eqref{eq:radial-flux-lipschitz}, yields
\begin{align*}
|u_j'(r)-u_j'(s)|=\big||u_j'(r)|-|u_j'(s)|\big|\leq
\left||u_j'(r)|^{p_j-1}-|u_j'(s)|^{p_j-1}\right|^{\frac{1}{p_j-1}}\leq C_R|r-s|^{\frac{1}{p_j-1}}
\end{align*}
for every $r,s\in[0,R]$, with $C_R$ independent of $j$. Moreover, since $2<p_j\leq p_0$, we have $|r-s|^{\frac{1}{p_j-1}}
\leq \max\{1,R\}|r-s|^{\frac{1}{p_0-1}}$. Consequently, enlarging $C_R$ if necessary, we obtain
\begin{equation*}
|u_j'(r)-u_j'(s)|
\leq C_R|r-s|^{\frac{1}{p_0-1}},
\qquad r,s\in[0,R],
\end{equation*}
uniformly in $j$. Thus the pairs $(u_j,u_j')$ are uniformly bounded and equicontinuous on $[0,R]$. By Arzel\`a--Ascoli, along a single subsequence $(u_j,u_j')\to(u_\ast,v)$ uniformly on $[0,R]$. For $0\le r\le R$,
\[
u_j(r)-u_j(0)=\int_0^r u_j'(s)\,ds.
\]

Passing to the limit gives
\[
u_\ast (r)-u_\ast (0)=\int_0^r v(s)\,ds,
\]
so $u_\ast \in C^1([0,R])$ and $v=u_\ast '$. Thus
\[
u_j\longrightarrow  u_\ast \qquad\text{in }C^1([0,R]).
\]

A diagonal subsequence over $R=1,2,\ldots$ gives the desired local $C^1$ convergence. By Lemma \ref{lem:uniform-critical-tail}, for every $\eta>0$ there exists $R>0$ such that
\[
\sup_j\int_{\mathbb H^n\setminus B_R^g(o)}u_j^{p_j^\star}\,dV_g<\eta.
\]

On $B_R^g(o)$, local uniform convergence implies
\[
\int_{B_R^g(o)}u_j^{p_j^\star}\,dV_g
\longrightarrow
\int_{B_R^g(o)}u_\ast ^{p_0^\star}\,dV_g.
\]

Since $\|u_j\|_{p_j^\star}=1$, first letting $j\to\infty$ and then $R\to\infty$ gives $\|u_\ast\|_{p_0^\star}=1$.

Set $a_0=(n-1)/p_0$ and $f_\ast (r)=e^{a_0r}u_\ast (r)$. Since $a_j\to a_0$ and $f_j\to f_\ast $ in $C^1$ on every compact interval, the corresponding ground-state densities converge uniformly there to
\[
h(r)\mathfrak D_{p_0}(-a_0f_\ast (r),f_\ast '(r))
+a_0^{p_0-1}h'(r)f_\ast (r)^{p_0}\ge0.
\] 

Nonnegativity follows from $h\ge0$, $h'\ge 0$, and the Bregman nonnegativity in Lemma \ref{lem:ground-state-identity}. Applying Fatou's lemma to the corresponding densities in
\eqref{eq:ground-state-radial-identity} gives
\begin{equation}
\begin{aligned}
\mathcal{E}_{p_0}(f_\ast)&=\omega_{n-1}\int_0^\infty
h(r)\mathfrak D_{p_0}(-a_0f_\ast ,f_\ast ')\,dr\\
&\qquad
+\omega_{n-1}a_0^{p_0-1}
\int_0^\infty h'(r)f_\ast ^{p_0}\,dr
\le
\liminf_{j\to\infty}Q_{p_j}(u_j)
\le\SN{p_0}.
\end{aligned}
\label{eq:finite-scale-ground-state-bound}
\end{equation}

Indeed, $Q_{p_j}(u_j)=S_{\lambda_j,p_j}-(\Lambda_{p_j}-\lambda_j)\|u_j\|_{p_j}^{p_j}<S_{\lambda_j,p_j}<\SN{p_j}$, and $\SN{p_j}\to\SN{p_0}$. In particular, the two integrals in \eqref{eq:finite-scale-ground-state-bound} are finite. Since $h(r)\ge h(1)>0$ for $r\ge1$ and $a_0>0$, applying \eqref{eq:ground-state-coercive-bound} and \eqref{eq:ground-state-quadratic-coercive-bound} to \eqref{eq:finite-scale-ground-state-bound} yields $\int_1^\infty|f_\ast '|^{p_0}\,dr<\infty$, and $\int_1^\infty f_\ast ^{p_0-2}|f_\ast '|^2\,dr<\infty$. Thus, with $g_\ast =f_\ast ^{p_0/2}$, one has $g_\ast '\in L^2(1,\infty)$. By Cauchy--Schwarz for $r\ge1$,
\[
|g_\ast (r)|
\le g_\ast (1)+(r-1)^{1/2}\|g_\ast '\|_{L^2(1,\infty)}
\le g_\ast (1)+r^{1/2}\|g_\ast '\|_{L^2(1,\infty)}.
\]

Since $2/p_0\in(0,1)$, the subadditivity inequality $(a+b)^{2/p_0}\le a^{2/p_0}+b^{2/p_0}$, for $a,b\ge0$, gives
\[
f_\ast (r)
\le g_\ast (1)^{2/p_0}
+\|g_\ast '\|_{L^2(1,\infty)}^{2/p_0}r^{1/p_0}
\le C(1+r^{1/p_0}).
\]

Using $1+r^{1/p_0}\le 2^{1-1/p_0}(1+r)^{1/p_0}$, and enlarging the constant if necessary, there is $C>0$ depending only on $g_\ast (1)$ and $\|g_\ast '\|_{L^2(1,\infty)}$ such that
\begin{equation}
f_\ast (r)\le C (1+r)^{1/p_0}.
\label{eq:finite-scale-ground-state-growth}
\end{equation}

Choose a smooth nonincreasing cutoff $\chi_R$ satisfying
\[
0\le\chi_R\le1,
\qquad
\chi_R=1\text{ on }[0,R],
\qquad
\chi_R=0\text{ on }[R^2,\infty),
\qquad
|\chi_R'|\le\frac{C}{r\log R}.
\]

Such a cutoff is obtained by fixing a smooth nonincreasing function $\eta:\mathbb R\to[0,1]$ with $\eta(t)=1$ for $t\le0$ and $\eta(t)=0$ for $t\ge1$, and setting $\chi_R(r)=\eta\left(\frac{\log(r/R)}{\log R}\right)$ for $r>0,\,R>1$, with $\chi_R(0)=1$.

Set $f_R\coloneqq \chi_R f_\ast$, and $u_{\ast,R}\coloneqq e^{-a_0r}f_R$. Then $f_R'=\chi_R'f_\ast +\chi_Rf_\ast '$. Since $f_R=f_\ast $ on $[0,R]$ and $f_R=0$ on $[R^2,\infty)$, we obtain with $p_0,a_0,f_R$ in the radial energy integral \eqref{eq:ground-state-radial-identity},
\begin{equation}
\begin{aligned}
Q_{p_0}(u_{\ast,R})
={}&\omega_{n-1}\int_0^R
h(r)\mathfrak D_{p_0}(-a_0f_\ast ,f_\ast ')\,dr\\
&+\omega_{n-1}\int_R^{R^2}
h(r)\mathfrak D_{p_0}(-a_0\chi_Rf_\ast ,
\chi_R'f_\ast +\chi_Rf_\ast ')\,dr\\
&+\omega_{n-1}a_0^{p_0-1}
\int_0^{\infty}h'(r)\chi_R(r)^{p_0}f_\ast (r)^{p_0}\,dr.
\end{aligned}
\label{eq:finite-scale-cutoff-decomposition}
\end{equation}

We now estimate the transition-region terms. By \eqref{eq:finite-scale-ground-state-growth}, $f_\ast ^{p_0}\lesssim(1+r)$ on $[1,\infty)$. Hence
\begin{equation}
\int_R^{R^2}f_\ast ^{p_0-2}|\chi_R'f_\ast |^2\,dr
\lesssim\frac{1}{(\log R)^2}
\int_R^{R^2}\frac{1+r}{r^2}\,dr
\longrightarrow0,
\label{eq:finite-scale-cutoff-quadratic-error}
\end{equation}
and
\begin{equation}
\int_R^{R^2}|\chi_R'f_\ast |^{p_0}\,dr
\lesssim\frac{1}{(\log R)^{p_0}}
\int_R^{R^2}\frac{1+r}{r^{p_0}}\,dr
\longrightarrow0.
\label{eq:finite-scale-cutoff-p-error}
\end{equation}

Using the upper Bregman estimate \eqref{eq:bregman-upper}, $|f_R|\le f_\ast $, $|f_R'|\le|\chi_R'f_\ast |+|f_\ast '|$, and $0\le h(r)\le1$ we obtain
\[
\begin{aligned}
h(r)\mathfrak D_{p_0}(-a_0f_R,f_R')
\lesssim f_\ast ^{p_0-2}|f_\ast '|^2
+f_\ast ^{p_0-2}|\chi_R'f_\ast |^2+|f_\ast '|^{p_0}+|\chi_R'f_\ast |^{p_0}.
\end{aligned}
\] 

Hence
\begin{align*}
0\le\int_R^{R^2}h(r)\mathfrak D_{p_0}(-a_0f_R,f_R')\,dr
\lesssim&\int_R^{R^2}f_\ast ^{p_0-2}|f_\ast '|^2\,dr
+\int_R^{R^2}|f_\ast '|^{p_0}\,dr\\
&+\int_R^{R^2}f_\ast ^{p_0-2}|\chi_R'f_\ast |^2\,dr
+\int_R^{R^2}|\chi_R'f_\ast |^{p_0}\,dr
\longrightarrow0.
\end{align*}

The first two terms vanish because $f_\ast ^{p_0-2}|f_\ast '|^2,|f_\ast '|^{p_0}\in L^1(1,\infty)$, and the last two vanish by \eqref{eq:finite-scale-cutoff-quadratic-error} and \eqref{eq:finite-scale-cutoff-p-error}.

On the other hand, by \eqref{eq:finite-scale-ground-state-bound}, we have $\int_R^\infty h(r)\mathfrak D_{p_0}(-a_0f_\ast ,f_\ast ')\,dr\to0$. Thus the Bregman part in \eqref{eq:finite-scale-cutoff-decomposition} converges to $\omega_{n-1}\int_0^\infty h(r)\mathfrak D_{p_0}(-a_0f_\ast ,f_\ast ')\,dr$.

Finally, dominated convergence applies to the $h'$ term because $0\le\chi_R^{p_0}\le1$, $\chi_R\to1$ pointwise, and the corresponding integral is finite by \eqref{eq:finite-scale-ground-state-bound}. Hence
\[
Q_{p_0}(u_{\ast,R})
\longrightarrow
\omega_{n-1}\int_0^\infty
h(r)\mathfrak D_{p_0}(-a_0f_\ast ,f_\ast ')\,dr
+\omega_{n-1}a_0^{p_0-1}
\int_0^\infty h'(r)f_\ast ^{p_0}\,dr=\mathcal{E}_{p_0}(f_\ast).
\]

Again using \eqref{eq:finite-scale-ground-state-bound}, this finally gives
\begin{equation}
\limsup_{R\to\infty}Q_{p_0}(u_{\ast,R})=\mathcal{E}_{p_0}(f_\ast)\le\SN{p_0}.
\label{eq:finite-scale-cutoff-upper}
\end{equation}

Each $u_{\ast,R}$ is compactly supported and belongs to $W^{1,p_0}$. Hence Nguyen's endpoint inequality gives $Q_{p_0}(u_{\ast,R})\ge\SN{p_0}\|u_{\ast,R}\|_{p_0^\star}^{p_0}$. Since $0\le\chi_R\le1$, $\chi_R\to1$ pointwise, and $u_\ast \in L^{p_0^\star}$, dominated convergence yields $\|u_{\ast,R}\|_{p_0^\star}^{p_0}\to\|u_\ast \|_{p_0^\star}^{p_0}=1$. Consequently, $\liminf_{R\to\infty}Q_{p_0}(u_{\ast,R})\ge\SN{p_0}$. Together with \eqref{eq:finite-scale-cutoff-upper},
\begin{equation}
Q_{p_0}(u_{\ast,R})\longrightarrow\SN{p_0},
\qquad
\|u_{\ast,R}\|_{p_0^\star}^{p_0}\longrightarrow1.
\label{eq:finite-scale-cutoff-limits}
\end{equation}

This proves the lemma.\end{proof}

\begin{proposition}[The finite-scale branch is impossible]
\label{prop:finite-scale-impossible}
The finite-scale alternative of Lemma \ref{lem:finite-scale-alternative} cannot occur.
\end{proposition}

\begin{proof}
Let
\[
\mathcal V(r)\coloneqq \operatorname{Vol}_g(B_r^g(o))
=\omega_{n-1}\int_0^r(\sinh t)^{n-1}\,dt,
\qquad r\ge0,
\]
and let $\rho=\mathcal V^{-1}$. Set $v_\ast(s)\coloneqq u_\ast(\rho(s))$ for $s>0$. Since
$\mathcal V'(r)=\omega_{n-1}(\sinh r)^{n-1}>0$ for $r>0$,
its inverse $\rho$ is smooth on $(0,\infty)$. Thus
$v_\ast\in C^1((0,\infty))$. Moreover, $u_\ast$ is nonnegative
and nonincreasing as a locally uniform limit of the $u_j$.
Since $\chi_R$ is also nonnegative and nonincreasing, the same
holds for $u_{\ast,R}=\chi_Ru_\ast$. The substitution
$s=\mathcal V(r)$ carries the radial volume measure
$\omega_{n-1}(\sinh r)^{n-1}\,dr$ to $ds$. Hence
$u_{\ast,R}\circ\rho$ is nonincreasing and equimeasurable with
$u_{\ast,R}$, and we take
\[
v_R(s)=u_{\ast,R}(\rho(s))
      =\chi_R(\rho(s))v_\ast(s)
\qquad(s>0)
\]
as the $C^1$ representative of the decreasing rearrangement of $u_{\ast,R}$. Since $\chi_R=1$ on $[0,R]$, we have $v_R=v_\ast$ pointwise on $(0,\mathcal V(R))$.

Put
\[
\mathcal R_R\coloneqq
\int_0^\infty
\left|\left(s^{1/p_0}v_R(s)\right)'\right|^{p_0}s^{p_0-1}\,ds.
\]

Nguyen's endpoint inequality and equimeasurable identity \cite[Eqs.~(2.12), (2.13)]{Nguyen2018}, together with the Euclidean sharp Sobolev inequality now give
\begin{equation}
Q_{p_0}(u_{\ast,R})
\ge
S_{p_0}\|u_{\ast,R}\|_{p_0^\star}^{p_0}
+(n-1)^{p_0}\mathcal R_R.
\label{eq:nguyen-derivative-defect}
\end{equation}

By Lemma \ref{lem:finite-scale-alternative}, $Q_{p_0}(u_{\ast,R})\to S_{p_0},\,\|u_{\ast,R}\|_{p_0^\star}^{p_0}\to1$. Consequently, \eqref{eq:nguyen-derivative-defect} yields $0\le (n-1)^{p_0}\mathcal R_R\le Q_{p_0}(u_{\ast,R})-S_{p_0}\|u_{\ast,R}\|_{p_0^\star}^{p_0}\to0$, so $\mathcal R_R\to0$ as $R\to\infty$.

Fix $0<a<b<\infty$. For every $R$ with $\mathcal V(R)>b$, the functions $s^{1/p_0}v_R(s)$ and $s^{1/p_0}v_\ast(s)$ agree on an open interval containing $[a,b]$. Their classical derivatives therefore agree on $[a,b]$, and
\[
0\le
\int_a^b\left|\left(s^{1/p_0}v_\ast(s)\right)'\right|^{p_0}
s^{p_0-1}\,ds
=
\int_a^b\left|\left(s^{1/p_0}v_R(s)\right)'\right|^{p_0}
s^{p_0-1}\,ds
\le\mathcal R_R.
\]

Letting $R\to\infty$ gives zero on the left. The integrand is
continuous and nonnegative, and $s^{p_0-1}>0$ on $[a,b]$.
Hence $(s^{1/p_0}v_\ast(s))'=0$ at every point of $[a,b]$.
As $a,b$ were arbitrary, $s^{1/p_0}v_\ast(s)$ is constant on
$(0,\infty)$. Since $0\le v_\ast(s)\le C_0$, this constant is
zero upon letting $s\downarrow0$. Thus $v_\ast\equiv0$, whereas
the change of variables $s=\mathcal V(r)$ gives $\int_0^\infty v_\ast(s)^{p_0^\star}\,ds=\|u_\ast\|_{p_0^\star}^{p_0^\star}=1$.
This contradiction excludes the finite-scale branch.\end{proof}

\subsection{The concentrating branch}
\label{subsec:concentrating-branch}

The concentrating scale used below is normalized by
\begin{equation}
\varepsilon_j
=
\left[
\frac{U_{p_j}(0)}
{S_{\lambda_j,p_j}^{1/(p_j^\star-p_j)}u_j(o)}
\right]^{p_j/(n-p_j)},
\label{eq:peak-scale}
\end{equation}
so that, with
\[
w_j(x)=
S_{\lambda_j,p_j}^{1/(p_j^\star-p_j)}
\varepsilon_j^{(n-p_j)/p_j}
 u_j(\exp_o(\varepsilon_jx)),
\]
one has $w_j(0)=U_{p_j}(0)$.

\begin{lemma}[Concentration scale and peak profile]
\label{lem:concentrating-scale-profile}
If $u_j(o)\to\infty$, then, after passage to a subsequence, the following hold:

\textup{(a)} there exists $c>0$ such that
\[
S_{\lambda_j,p_j}\ge c
\]
for all sufficiently large $j$, and consequently the peak scales \eqref{eq:peak-scale} satisfy $\varepsilon_j\to0$;

\textup{(b)} for every fixed $R>0$,
\[
w_j\longrightarrow U_{\png}
\qquad\text{in }C^1([0,R]).
\]
\end{lemma}

\begin{proof}
Put $p_0=\png$ and
\[
\rho_j\coloneqq
\left(\frac{U_{p_j}(0)}{u_j(o)}\right)^{p_j/(n-p_j)}\to0,
\hspace{1.6mm}
A_{\rho_j}(r)\coloneqq
\left(\frac{\sinh(\rho_jr)}{\rho_jr}\right)^{n-1},
\hspace{1.6mm}
\widetilde w_j(r)\coloneqq
\rho_j^{(n-p_j)/p_j}u_j(\rho_jr).
\]

By radial monotonicity, $0<\widetilde w_j(r)\le\widetilde w_j(0)=U_{p_j}(0)$ for all $r\ge0$. Apply \eqref{eq:radial-flux} at $\rho_jr$, change variables $s=\rho_jt$, and use $\widetilde w_j'(r)=\rho_j^{n/p_j}u_j'(\rho_jr)$. Multiplication by $\rho_j^{-(n-p_j)/p_j}$ gives, for every $r\ge0$,
\begin{equation}
\begin{aligned}
\widetilde F_j(r)
&\coloneqq
-r^{n-1}A_{\rho_j}(r)|\widetilde w_j'(r)|^{p_j-2}\widetilde w_j'(r)\\&\qquad=\int_0^r t^{n-1}A_{\rho_j}(t)
\left(S_{\lambda_j,p_j}\widetilde w_j(t)^{p_j^\star-1}
+\rho_j^{p_j}\lambda_j\widetilde w_j(t)^{p_j-1}\right)dt.\end{aligned}
\label{eq:concentrating-radial-flux}
\end{equation}
Fix $R>0$. The functions $A_{\rho_j}$ and $A_{\rho_j}'$ are uniformly bounded on $[0,R]$ and $A_{\rho_j}\ge1$. The integral in \eqref{eq:concentrating-radial-flux} is bounded by $C_Rr^n$ since $U_{p_j}(0)$, $\lambda_j$ and $S_{\lambda_j,p_j}$ are bounded. Hence $|\widetilde w_j'|^{p_j-1}\le C_Rr$. Differentiating the flux for $0<r\le R$ gives
\[
\bigl(|\widetilde w_j'|^{p_j-1}\bigr)'
=S_{\lambda_j,p_j}\widetilde w_j^{p_j^\star-1}
+\rho_j^{p_j}\lambda_j\widetilde w_j^{p_j-1}
-\left(\frac{n-1}{r}+\frac{A_{\rho_j}'}{A_{\rho_j}}\right)|\widetilde w_j'|^{p_j-1}.
\]
The right-hand side is bounded by $C_R$ in absolute value. Since $\widetilde w_j'(0)=0$, the same inverse-power estimate as in the proof of Lemma~\ref{lem:finite-scale-alternative} gives uniform equicontinuity of $\widetilde w_j'$ on $[0,R]$. Arzel\`a--Ascoli and a diagonal extraction therefore yield $\widetilde w_j\to\widetilde W$ in $C^1([0,R])$ for every $R>0$. Passing to a further subsequence, $S_{\lambda_j,p_j}\to S_\ast\ge0$. Since $A_{\rho_j}\to1$ uniformly on $[0,R]$ and $\rho_j^{p_j}\lambda_j\to0$, \eqref{eq:concentrating-radial-flux} yields
\begin{equation}
\widetilde F_j\longrightarrow\widetilde F,
\quad
\widetilde F(r)
\coloneqq -r^{n-1}|\widetilde W'(r)|^{p_0-2}\widetilde W'(r)
=S_\ast \int_0^r t^{n-1}\widetilde W(t)^{p_0^\star-1}\,dt,
\label{eq:concentrating-limiting-flux}
\end{equation}
uniformly on $[0,R]$. If $S_\ast =0$, then the right hand side of \eqref{eq:concentrating-limiting-flux} is identically zero, and therefore $\widetilde W'\equiv0$. Hence $\widetilde W\equiv U_{p_0}(0)$. For every fixed $R>0$, the normalization of $u_j$ gives $1\ge\int_{B_{\rho_jR}^g(o)}u_j^{p_j^\star}\,dV_g$. Changing the variable $s=\rho_jr$, gives
\[
u_j(\rho_jr)^{p_j^\star}=\rho_j^{-n}\widetilde w_j(r)^{p_j^\star},
\qquad
(\sinh(\rho_jr))^{n-1}\rho_j\,dr
=\rho_j^n r^{n-1}A_{\rho_j}(r)\,dr.
\]

Thus the two powers of $\rho_j$ cancel and
\begin{equation}
1\ge\int_{B_R}A_{\rho_j}(x)\widetilde w_j(x)^{p_j^\star}\,dx,
\label{eq:concentrating-local-mass-change}
\end{equation}
where $A_{\rho_j}(x)$ denotes the radial function $A_{\rho_j}(|x|)$. Passing to the limit in \eqref{eq:concentrating-local-mass-change} gives $1\ge\omega_{n-1}U_{p_0}(0)^{p_0^\star}\frac{R^n}{n}$, which is impossible for sufficiently large $R$. Thus $S_\ast >0$, and $S_{\lambda_j,p_j}\ge S_\ast /2$ for all sufficiently large $j$.

From \eqref{eq:peak-scale}, the convergence $S_{\lambda_j,p_j}\to S_\ast >0$, the uniform upper and lower bounds for $U_{p_j}(0)$, and $u_j(o)\to\infty$, it follows that $\varepsilon_j\to0$. This proves (a).

Moreover, direct substitution of the definitions gives
\begin{equation*}
w_j(r)=\widetilde w_j\left(S_{\lambda_j,p_j}^{-1/p_j}r\right).
\end{equation*}

Since $S_{\lambda_j,p_j}^{-1/p_j}\to S_\ast^{-1/p_0}>0$, the dilated intervals $S_{\lambda_j,p_j}^{-1/p_j}[0,R]$ lie in a fixed compact interval. Local $C^1$ convergence of $\widetilde w_j$ and the chain rule therefore give $w_j\to W$ in $C^1([0,R])$ along the same subsequence, where $W(r)=\widetilde W(S_\ast^{-1/p_0}r)$. In particular $W'(0)=0$. The limiting flux relation \eqref{eq:concentrating-limiting-flux} then yields
\begin{equation}
W'(r)=-r^{-(n-1)/(p_0-1)}
\left(\int_0^r t^{n-1}W(t)^{p_0^\star-1}\,dt\right)^{1/(p_0-1)}\quad(r>0),\qquad W(0)=U_{p_0}(0).
\label{eq:concentrating-limit-integral-equation}
\end{equation}

The limit $W$ is nonincreasing by \eqref{eq:concentrating-limit-integral-equation}, and $W(0)=U_{p_0}(0)>0$. Since $w_j>0$ and $w_j\to W$ locally uniformly, $W\ge0$. If $W(r_0)=0$ for some first $r_0>0$, then
\[
\int_0^{r_0}t^{n-1}W(t)^{p_0^\star-1}\,dt>0,
\]
so the integral equation gives $W'(r_0)<0$, contradicting $W\ge0$. Hence $W>0$ on every compact interval.

Let $W_1,W_2>0$ solve the same integral equation with the same initial value. On $[0,R]$, positivity gives $W_i\ge m_R>0$, while continuity gives $W_i\le M_R$. The map $s\mapsto s^{p_0^\star-1}$ is Lipschitz on $[m_R,M_R]$. If
\[
F_i(r)\coloneqq\int_0^r t^{n-1}W_i(t)^{p_0^\star-1}\,dt\qquad (i=1,2),
\]
then
\[
|F_1(r)-F_2(r)|
\le C_Rr^n\|W_1-W_2\|_{L^\infty(0,r)}.
\]

Since $c_Rr^n\le F_i(r)\le C_Rr^n$ for $0<r\le R$, the map $s\mapsto s^{1/(p_0-1)}$ has derivative bounded by $C_Rr^{-n(p_0-2)/(p_0-1)}$ on $[c_Rr^n,C_Rr^n]$. Then the mean-value theorem gives
\[
|F_1(r)^{1/(p_0-1)}-F_2(r)^{1/(p_0-1)}|
\le C_Rr^{-n(p_0-2)/(p_0-1)}|F_1(r)-F_2(r)|.
\]

Consequently, the integral equation \eqref{eq:concentrating-limit-integral-equation} gives
\[
|W_1'(r)-W_2'(r)|
\le C_R r^{1/(p_0-1)}
\|W_1-W_2\|_{L^\infty(0,r)}.
\]

Set $D(r)\coloneqq\max_{0\le s\le r}|W_1(s)-W_2(s)|$ for $0\le r\le R$. The function $D$ is continuous and $D(0)=0$. For $0\le s\le r$, integration of the preceding estimate from $0$ to $s$ gives
\[
|W_1(s)-W_2(s)|\le C_R\int_0^s t^{1/(p_0-1)}D(t)\,dt
\le C_R\int_0^r t^{1/(p_0-1)}D(t)\,dt.
\]

Taking the maximum over $s\in[0,r]$ and applying Gr\"onwall's inequality yields $D\equiv0$ on $[0,R]$, since $t^{1/(p_0-1)}\in L^1(0,R)$. As $U_{p_0}$ satisfies \eqref{eq:concentrating-limit-integral-equation} and $U_{p_0}(0)=W(0)$, we conclude $W=U_{p_0}$ on every compact interval. This proves (b).
\end{proof}

The finite-scale branch having been excluded, we are left with the case $u_j(0)\to\infty$. Lemma \ref{lem:concentrating-scale-profile} gives both $\varepsilon_j\to0$ and the local Euclidean profile. The peak scale is the one in \eqref{eq:peak-scale}. The following lemma proves the two-scale pointwise estimates needed for the concentrating energy estimate.

\begin{lemma}[Two-scale decay in the concentrating branch]
\label{lem:two-scale-decay}
Let $n\ge4$ and $p_0=\png$. Let $(p_j,\lambda_j,u_j)$ be a sequence given by Proposition~\ref{prop:regularization-sequence}, with the positive radial extremals centered at $o$. In particular, $p_j\uparrow p_0$, $0<\lambda_j<\Lambda_{p_j}$ and $\Lambda_{p_j}-\lambda_j\to0$. Assume $u_j(o)\to\infty$. Let $\varepsilon_j$ and $w_j$ be the peak scale and rescaled
profile from \eqref{eq:peak-scale}. Then, after passage to a subsequence, there
exist constants $C>0$, $a>0$, $\beta_0>0$, and a compact interval $\widetilde I=[p_0-\widetilde\delta_n,p_0]\subset I$, with $0<\widetilde\delta_n<\delta_n$, containing $p_j$ for all sufficiently large $j$, such that
\begin{align}
w_j(r)&\le C(1+r)^{-\beta_0},
&&1\le r\le\varepsilon_j^{-1},
\label{eq:two-scale-core-decay}\\
w_j(r)&\le C\varepsilon_j^{\beta_0}e^{-a\varepsilon_jr},
&&r\ge\varepsilon_j^{-1},
\label{eq:two-scale-far-decay}
\end{align}
and
\begin{equation}
\inf_{p\in\widetilde I}\bigl(\beta_0p^\star-n-2\bigr)>0,
\qquad
\inf_{p\in\widetilde I}\bigl(ap^\star-n+1\bigr)>0.
\label{eq:two-scale-exponent-gaps}
\end{equation}
\end{lemma}

\begin{proof}
We divide the construction into four steps.

\smallskip
\noindent\textbf{Step~1 (Choice of uniform exponents).}
Set
\[
\bar\beta_n\coloneqq\frac{n+2}{p_0^\star},
\qquad
\beta_p\coloneqq\frac{n-p}{p-1},
\qquad
\alpha_p\coloneqq\frac{n-1}{p}.
\]

At the endpoint $p=p_0=\png$, these quantities are
\[
\bar\beta_n=\frac{(n+2)(n-3)}{2n},
\qquad
\beta_{p_0}=\frac{n(n-3)}{n+1},
\qquad
\alpha_{p_0}=\frac{(n-1)^2}{2n}.
\]

A direct calculation gives, for $n\ge4$,
\begin{equation}
\beta_{p_0}-\bar\beta_n
=\frac{(n-3)(2+(n+1)(n-4))}{2n(n+1)}>0.
\label{eq:v12-beta-gap-1}
\end{equation}

Since $\bar\beta_n p_0^\star=n+2$, the strict gap in
\eqref{eq:v12-beta-gap-1} leaves room to choose $\beta_0$ with
$\beta_0p_0^\star>n+2$ and $\beta_0<\beta_{p_0}$.

For $n=4$ and $n=5$, fix
\[
\beta_0=\begin{cases}
\frac{151}{200},&n=4,\\[1mm]
\frac{141}{100},&n=5.
\end{cases}
\]

These choices lie strictly between the corresponding endpoint values:
\[
\bar\beta_4=\frac34<\frac{151}{200}<\frac45=\beta_{p_0}\quad(n=4),
\qquad
\bar\beta_5=\frac75<\frac{141}{100}<\frac53=\beta_{p_0}\quad(n=5).
\]

For $n\ge6$, choose $\beta_0$ in Step~3 according to \eqref{eq:beta_0-choice}; the additional endpoint-gap cap in that choice ensures $\bar\beta_n<\beta_0<\beta_{p_0}$. Hence, in every dimension $n\ge4$,
\[
\beta_0<\beta_{p_0},
\qquad
\beta_0p_0^\star>n+2.
\]

By continuity of the two functions of $p$ in these inequalities, we may choose a sufficiently small $\widetilde\delta_n\in(0,\delta_n)$ and set
\[
\widetilde I=[p_0-\widetilde\delta_n,p_0]\subset I
\]
so that, for every $p\in\widetilde I$,
\begin{equation}
\beta_0<\beta_p,
\qquad
\beta_0p^\star>n+2.
\label{eq:v12-beta-choice}
\end{equation}

In particular, each strict inequality is uniform on the compact interval $\widetilde I$. It remains to choose the exponential exponent $a$. Since
$p_0^\star>p_0$, the interval
\[
\frac{n-1}{p_0^\star}<a<\alpha_{p_0}
\]
is nonempty. For $n=4$ choose $a=1$, and for $n=5$ choose $a=3/2$;
for $n\ge6$, choose any $a$ in this interval. Since
$\alpha_p=(n-1)/p$ is decreasing in $p$, continuity allows us to
shrink $\widetilde I$ so that
\begin{equation}
a<\alpha_{p_0}=\inf_{p\in\widetilde I}\alpha_p,
\qquad
\inf_{p\in\widetilde I}(ap^\star-n+1)>0.
\label{eq:v12-a-choice}
\end{equation}

Later continuity arguments may shrink $\widetilde I$ further but all the strict inequalities derived above are preserved under such a restriction.

\smallskip
\noindent\textbf{Step 2 (The inner supersolution).}
Set
\[
\zeta_n\coloneqq
\begin{cases}
\frac{3}{20},&n=4,\\[1mm]
\frac{1}{10},&n=5,\\[1mm]
0,&n\ge6,
\end{cases}
\hspace{2em}
\beta_1\coloneqq\beta_0+2\zeta_n=\begin{cases}
\frac{211}{200},&n=4,\\[1mm]
\frac{161}{100},&n=5,\\[1mm]
\beta_0,&n\ge6,
\end{cases}.
\]

For $0<\varepsilon r\le1$, put
\[
t\coloneqq\varepsilon r,
\qquad
V_\varepsilon(r)\coloneqq r^{-\beta_0}
\exp\bigl(\zeta_n(1-(\varepsilon r)^2)\bigr),
\qquad
s(t)\coloneqq\beta_0+2\zeta_n t^2.
\]

Thus $-rV_\varepsilon'(r)/V_\varepsilon(r)=s(t)$. Denote the rescaled radial operator of \eqref{eq:exact-rescaled-equation} by
\begin{equation}
\mathcal L_{\varepsilon,p,\lambda}z
\coloneqq
-\frac1{r^{n-1}A_\varepsilon(r)}
\left(r^{n-1}A_\varepsilon(r)|z'|^{p-2}z'\right)'
-\varepsilon^p\lambda z^{p-1}.
\label{eq:v12-rescaled-operator}
\end{equation}

Substitution of $z=V_\varepsilon$ in \eqref{eq:v12-rescaled-operator} gives
\begin{align}
\mathcal L_{\varepsilon,p,\lambda} V_\varepsilon
= r^{-p}V_\varepsilon^{p-1}s(t)^{p-1}
K_{p,\lambda,\beta_0,\zeta_n}(t),
\label{eq:v12-inner-power-operator}
\end{align}
where
\begin{equation*}
\begin{aligned}
K_{p,\lambda,\beta,\zeta}(t)\coloneqq{}&
 n-p-(p-1)(\beta+2\zeta t^2)
 +(n-1)(t\coth t-1)\\
&+\frac{4\zeta(p-1)t^2}{\beta+2\zeta t^2}
 -\frac{\lambda t^p}{(\beta+2\zeta t^2)^{p-1}}.
\end{aligned}
\end{equation*}

At $t=0$ the expression is defined by continuity, with $t\coth t$ assigned its limiting value $1$.

We first establish a strict endpoint inequality. Put
\[
{A_n^{\mathrm{in}}}\coloneqq n-p_0-(p_0-1)\bar\beta_n
=\frac{(n+1)(n-3)(n-4)}{2n(n-1)}
 +\frac{n-3}{n(n-1)}>0,\qquad n\ge4.
\]

For $0<t\le1$, the function $g(t)\coloneqq t^{-2}(t\coth t-1)$ is decreasing. Indeed, $g'(t)=t^{-3}(2-t\coth t-t^2(\sinh t)^{-2})$. After multiplication by $\sinh^2t$, the sign is the opposite of that of $K(t)\coloneqq t\sinh t\cosh t+t^2-2\sinh^2t$. Since $K(0)=K'(0)=K''(0)=K'''(0)=0$, and $K^{(4)}(t)=8t\sinh(2t)\ge0$, we have $K(t)\ge0$, hence $g'(t)\le0$. Therefore
\[
t\coth t-1\ge(\coth1-1)t^2=\frac{2t^2}{e^2-1}>\frac5{16}t^2.
\]

For $n\ge6$, $\zeta_n=0$, so $V_\varepsilon(r)=r^{-\beta_0}$ on the inner region. Since $p_0>2$ and $t^{p_0}\le t^2$ on $[0,1]$,
\begin{equation}
K_{p_0,\Lambda_{p_0},\bar\beta_n,0}(t)
\ge {A_n^{\mathrm{in}}}+B t^2,
\qquad
B\coloneqq\frac5{16}(n-1)-\Lambda_{p_0}\bar\beta_n^{1-p_0}.
\label{eq:v12-inner-K-lower}
\end{equation}

If $B\ge0$, \eqref{eq:v12-inner-K-lower} is at least ${A_n^{\mathrm{in}}}>0$. If $B<0$, it suffices to check the value at $t=1$ in \eqref{eq:v12-inner-K-lower}. Recall $a_0=\alpha_{p_0}=(n-1)/p_0=(n-1)^2/(2n)$ and $\Lambda_{p_0}=a_0^{p_0}$. 

\medskip
For $n\ge7$,
\[
\bar\beta_n - a_0=\frac{n-7}{2n}\ge0,
\qquad
{A_n^{\mathrm{in}}}+\frac5{16}(n-1)>a_0,
\]
where the second inequality follows from
\[
{A_n^{\mathrm{in}}}+\frac5{16}(n-1)-a_0
=\frac{5n^3-34n^2+37n+56}{16n(n-1)}=\frac{5(n - 7)}{16}+\frac{n + 7}{2n(n-1)}+\frac38>0.
\]

Consequently,
\[
\bar\beta_n^{p_0-1}
\left[{A_n^{\mathrm{in}}}+\frac5{16}(n-1)\right]>a_0^{p_0}=\Lambda_{p_0}.
\]

For $n=6$, the value of the preceding constant is $A_n^{\mathrm{in}}=4/5$, and hence
\[
\bar\beta_6^{p_0-1}
\left[{A_n^{\mathrm{in}}}+\frac5{16}(6-1)\right]-\Lambda_{p_0}
=2^{7/5}\frac{189}{80}-\left(\frac{25}{12}\right)^{12/5}>0.
\]

It follows that, for $n\ge6$, the function $K_{p_0,\Lambda_{p_0},\bar\beta_n,0}$ has a strictly positive minimum on $[0,1]$. By continuity in $\beta$ and compactness of $[0,1]$, there are $\eta_n^{\mathrm{in}}>0$ and $\widetilde c_n>0$ such that
\begin{equation}
K_{p_0,\Lambda_{p_0},\beta,0}(t)\ge2\widetilde c_n
\qquad\left(0\le t\le1,\ \bar\beta_n\le\beta\le
\bar\beta_n+\eta_n^{\mathrm{in}}\right).
\label{eq:v12-inner-beta-uniform}
\end{equation}

\medskip
For $n=4$, we have
\[
p_0=\frac83,\quad p_0^\star=8,\quad a_0=\frac98,
\quad \Lambda_{p_0}=\left(\frac98\right)^{8/3}<\frac75,
\quad \beta_0=\frac{151}{200},\quad \zeta_4=\frac3{20}.
\]

Writing $x=t^2$ and $s_4=\frac{151}{200}+\frac3{10}x$, the estimate
$t\coth t-1>\frac5{16}t^2$ gives
\[
K_{p_0,\Lambda_{p_0},\beta_0,\zeta_4}(t)
\ge\frac3{40}+xB_4(x),
\qquad
B_4(x)\coloneqq\frac7{16}+\frac1{s_4}
-\frac{\Lambda_{p_0}x^{1/3}}{s_4^{5/3}}.
\]

Since $x^{1/3}\le(x+2)/3$ on $[0,1]$, we have $B_4(x)\ge T_4(x)$, where
\[
T_4(x)\coloneqq\frac7{16}+\frac1{s_4}
-\frac{\Lambda_{p_0}(x+2)}{3s_4^{5/3}}.
\]

Differentiation gives
\[
T_4'(x)=-\frac3{10s_4^2}
+\frac{\Lambda_{p_0}(49/200+x/5)}{3s_4^{8/3}}<0.
\]

Indeed, $s_4\ge151/200$ implies
$(9/10)s_4^{2/3}>18/25>(7/5)(89/200)
\ge\Lambda_{p_0}(49/200+x/5)$. Also
\[
T_4(1)>\frac7{16}+\frac9{10}-\frac{35}{27}
=\frac{89}{2160}>0.
\]

Thus $K_{p_0,\Lambda_{p_0},\beta_0,\zeta_4}(t)\ge3/40$ on $[0,1]$.

\medskip
For $n=5$, we have
\[
p_0=\frac52,\quad p_0^\star=5,\quad a_0=\frac85,
\quad \Lambda_{p_0}=\left(\frac85\right)^{5/2}<\frac{13}{4},
\quad \beta_0=\frac{141}{100},\quad \zeta_5=\frac1{10}.
\]

Writing $x=t^2$ and $s_5=\frac{141}{100}+\frac15x$, we obtain
\[
K_{p_0,\Lambda_{p_0},\beta_0,\zeta_5}(t)
\ge\frac{77}{200}+xB_5(x),
\qquad
B_5(x)\coloneqq\frac{19}{20}+\frac3{5s_5}
-\frac{\Lambda_{p_0}x^{1/4}}{s_5^{3/2}}.
\]

Since $x^{1/4}\le(x+3)/4$ on $[0,1]$, we have $B_5(x)\ge T_5(x)$, where
\[
T_5(x)\coloneqq\frac{19}{20}+\frac3{5s_5}
-\frac{\Lambda_{p_0}(x+3)}{4s_5^{3/2}}.
\]

Differentiation gives
\[
T_5'(x)=-\frac3{25s_5^2}
-\frac{\Lambda_{p_0}(51/100-x/10)}{4s_5^{5/2}}<0,
\]
and
\[
T_5(1)>\frac{19}{20}+\frac{37}{100}-\frac{13}{8}
=-\frac{61}{200}.
\]

As $0\le x\le1$, this implies
$K_{p_0,\Lambda_{p_0},\beta_0,\zeta_5}(t)>2/25$ on $[0,1]$.

{
For $n=4,5$, the explicit estimates above give
$K_{p_0,\Lambda_{p_0},\beta_0,\zeta_n}(t)\ge3/40$ on $[0,1]$;
we may therefore take $\widetilde c_n=3/80$ in these two dimensions.
For $n\ge6$, the choice of $\beta_0$ in \eqref{eq:beta_0-choice}
places it in the interval of \eqref{eq:v12-inner-beta-uniform}, so that
$K_{p_0,\Lambda_{p_0},\beta_0,0}(t)\ge2\widetilde c_n$.
Thus, in every dimension,
\begin{equation}
K_{p_0,\Lambda_{p_0},\beta_0,\zeta_n}(t)\ge2\widetilde c_n
\qquad(0\le t\le1).
\label{eq:v12-inner-endpoint-margin}
\end{equation}

The map $(p,t)\mapsto K_{p,\Lambda_p,\beta_0,\zeta_n}(t)$ is continuous on $\widetilde I\times[0,1]$. By compactness and \eqref{eq:v12-inner-endpoint-margin}, after shrinking $\widetilde I$ we have $K_{p,\Lambda_p,\beta_0,\zeta_n}(t)\ge\widetilde c_n$ throughout this set. Since the coefficient of $\lambda$ in $K_{p,\lambda,\beta_0,\zeta_n}(t)$ is nonpositive and $\lambda_j<\Lambda_{p_j}$, it follows for all sufficiently large $j$ that}
\begin{equation}
K_{p_j,\lambda_j,\beta_0,\zeta_n}(t)\ge \widetilde c_n
\qquad(0\le t\le1).
\label{eq:v12-inner-K-uniform}
\end{equation}

Since $s(t)\ge\beta_0$, define
\begin{equation}\label{def:inner-margin-constant}
c_n^{\mathrm{in}}\coloneqq
\widetilde c_n\inf_{p\in\widetilde I}\beta_0^{p-1}>0.
\end{equation}

Then \eqref{eq:v12-inner-power-operator}, \eqref{eq:v12-inner-K-uniform} and \eqref{def:inner-margin-constant} give
\begin{equation}\label{eq:v12-inner-linear-super}
\mathcal L_{\varepsilon_j,p_j,\lambda_j}V_{\varepsilon_j}
\ge c_n^{\mathrm{in}} r^{-p_j}V_{\varepsilon_j}^{p_j-1}
\qquad(0<r\le\varepsilon_j^{-1}).
\end{equation}

Finally, by Lemma \ref{lem:concentrating-scale-profile}, $w_j\to U_{p_0}$ locally uniformly and by \eqref{eq:euclidean-bubble-large-radius}, $U_{p_0}(r)\asymp r^{-\beta_{p_0}}$. Since $\beta_0<\beta_{p_0}$, $r^{\beta_0}U_{p_0}(r)\to0$. Thus every sufficiently large fixed $R_0$ satisfies $U_{p_0}(R_0)<\frac12 R_0^{-\beta_0}$. Once such an $R_0$ is fixed, local convergence gives $w_j(R_0)<R_0^{-\beta_0}$ for all sufficiently large $j$ (depending on $R_0$). Because $V_{\varepsilon_j}(R_0)\ge R_0^{-\beta_0}$ whenever $\varepsilon_jR_0\le1$, we get the boundary inequality \begin{equation}
w_j(R_0)<V_{\varepsilon_j}(R_0).
\label{eq:v12-inner-boundary}
\end{equation}

For $1<p<n$ and $s\ge0$, set $\phi_p(s)\coloneqq s^{p-1}\bigl(n-1-(p-1)s\bigr)$. The function $\phi_p$ has a unique maximum $\Lambda_p$ at $\alpha_p=(n-1)/p$. Put $\alpha_0\coloneqq\alpha_{p_0}$.

\smallskip
\noindent\textbf{Step 3 (The outer hyperbolic supersolution).}
Set
\[
d_n \coloneqq \bar\beta_n-\alpha_0,
\qquad
E(t) \coloneqq e^{-2(t-1)},
\qquad t\ge1.
\]

We first establish the outer estimate at $p_0$ and then use continuity in $p$ with the slope $\alpha_p$.

For every $\beta$ such that $\ell_\beta(y)>0$ on $[0,1]$, put
\[
d(\beta) \coloneqq \beta-\alpha_0,
\qquad
\ell_\beta(y) \coloneqq \alpha_0+d(\beta)y,
\qquad0\le y\le1,
\]
and, for $y>0$, set
\[
t(y) \coloneqq 1-\frac12\log y.
\]

Define
\begin{align}
\mathcal R_{n,\beta}(y) \coloneqq {}&
\frac1y\Bigl[
\phi_{p_0}(\ell_\beta(y))-\phi_{p_0}(\alpha_0)
\notag\\
&\quad +(n-1)(\coth t(y)-1)\ell_\beta(y)^{p_0-1}
-2(p_0-1)d(\beta)y\ell_\beta(y)^{p_0-2}
\Bigr].
\label{eq:v12-R-beta}
\end{align}

The first quotient extends continuously to $y=0$ because $\phi_{p_0}'(\alpha_0)=0$; explicitly,
\[
\frac{\phi_{p_0}(\alpha_0+d y)-\phi_{p_0}(\alpha_0)}{y}
=d\int_0^1\phi_{p_0}'(\alpha_0+sdy)\,ds.
\]

The second quotient is also continuous because
\[
\frac{\coth t(y)-1}{y}
=\frac{2e^{-2}}{1-e^{-2}y}.
\]

Hence $(\beta,y)\mapsto\mathcal R_{n,\beta}(y)$ is continuous wherever $\ell_\beta$ stays positive on $[0,1]$.

\medskip
For $n\ge6$, the endpoint estimate at $\bar\beta_n$ is
\begin{equation}
\inf_{0\le y\le1}\mathcal R_{n,\bar\beta_n}(y)>0.
\label{eq:v12-R-endpoint-positive}
\end{equation}

Indeed, put $d=d_n$. Since
\[
\frac{|d|}{\alpha_0}=\frac{|n-7|}{(n-1)^2}\le\frac1{24},
\]
we have
\begin{equation}
\frac{23}{24}\alpha_0\le \alpha_0+dy\le\frac{25}{24}\alpha_0
\qquad(0\le y\le1).
\label{eq:v12-outer-ell-bounds}
\end{equation}

Moreover,
\begin{align}
-\phi_{p_0}''(s)
&=(p_0-1)s^{p_0-3}
\bigl[p_0(p_0-1)s-(p_0-2)(n-1)\bigr]\notag\\
&\le p_0(p_0-1)^2s^{p_0-2}
\le5\left(\frac{25}{24}\right)^{2/5}\alpha_0^{p_0-2}
\label{eq:v12-outer-phi-second}
\end{align}
throughout the interval in \eqref{eq:v12-outer-ell-bounds}. By \eqref{eq:v12-outer-phi-second} and $\phi_{p_0}'(\alpha_0)=0$, Taylor's formula gives
\begin{equation}
\phi_{p_0}(\alpha_0+dy)-\phi_{p_0}(\alpha_0)
\ge-
\frac52\left(\frac{25}{24}\right)^{2/5}
\alpha_0^{p_0-2}d^2y^2.
\label{eq:v12-outer-phi-taylor}
\end{equation}

Also
\[
\coth t(y)-1\ge2e^{-2}y,
\qquad p_0-1\le\frac75,
\qquad \frac{d_+}{\alpha_0}\le\frac1{24},
\]
where $d_+=\max\{d,0\}$. Using
\eqref{eq:v12-outer-ell-bounds}, \eqref{eq:v12-outer-phi-taylor}, and
noting that the derivative term in \eqref{eq:v12-R-beta} is nonnegative when
$d<0$, we obtain
\begin{align}
\mathcal R_{n,\bar\beta_n}(y)
\ge{}&\alpha_0^{p_0-1}\Biggl[
2e^{-2}(n-1)\left(\frac{23}{24}\right)^{7/5}
-\frac7{60}\left(\frac{25}{24}\right)^{2/5}
-\frac{5n}{2304}\left(\frac{25}{24}\right)^{2/5}
\Biggr].
\label{eq:v12-R-explicit-lower}
\end{align}

Here we used $\alpha_0\le n/2$ and $d^2/\alpha_0\le\alpha_0/576\le n/1152$. Since $e^{-2}>1/8$, $(23/24)^{7/5}>(23/24)^2>9/10$ and $(25/24)^{2/5}<25/24$, the bracket in \eqref{eq:v12-R-explicit-lower} is bounded below by
\[
\frac9{40}(n-1)-\frac{175}{1440}
-\frac{125n}{55296}=\frac{61583}{276480}(n-6)+\frac{3041}{3072}>0,
\quad n\ge6.
\]

This proves \eqref{eq:v12-R-endpoint-positive}. By continuity in $\beta$, there exists $\eta_n^\mathrm{out}>0$ and ${c_n^{\mathrm{out}}}>0$ such that
\begin{equation}
\mathcal R_{n,\beta}(y)\ge2c_n^{\mathrm{out}}
\qquad(0\le y\le1,\ \bar\beta_n\le\beta\le\bar\beta_n+\eta_n^\mathrm{out}).
\label{eq:v12-R-beta-positive}
\end{equation}

For $n\ge6$, finally choose $\beta_0$ sufficiently close to
$\bar\beta_n$ that
\begin{equation}\label{eq:beta_0-choice}
\bar\beta_n<\beta_0<\bar\beta_n+
\min\{\eta_n^{\mathrm{in}},\eta_n^\mathrm{out},
\beta_{p_0}-\bar\beta_n\}.
\end{equation}

Then the inner bound \eqref{eq:v12-inner-endpoint-margin} and the outer bound \eqref{eq:v12-R-beta-positive} hold at the selected $\beta_0$, and $\beta_1=\beta_0$.

\medskip
For $n=4$, we have $p_0=8/3$, $\alpha_0=9/8$,
$\beta_1=211/200$, and $d(\beta_1)=-7/100$. Thus
$\ell_{\beta_1}(y)\in[211/200,9/8]$. Direct differentiation gives
$|\phi_{p_0}''(s)|<25/3$ on this interval, so Taylor's formula yields
\[
\frac{\phi_{p_0}(\ell_{\beta_1}(y))-\phi_{p_0}(\alpha_0)}{y}
\ge-\frac{49}{2400}.
\]

Moreover, $(\coth t(y)-1)/y>1/4$, $\ell_{\beta_1}(y)>1$, and the final
term in \eqref{eq:v12-R-beta} is positive because $d(\beta_1)<0$. Hence
\begin{equation}
\mathcal R_{4,\beta_1}(y)>\frac34-\frac{49}{2400}
=\frac{1751}{2400}>0
\qquad(0\le y\le1).
\label{eq:v12-R-n4-positive}
\end{equation}

\medskip
For $n=5$, we have $p_0=5/2$, $\alpha_0=8/5$,
$\beta_1=161/100$, and $d(\beta_1)=1/100$. Thus
$\ell_{\beta_1}(y)\in[8/5,161/100]$. Direct differentiation gives
$|\phi_{p_0}''(s)|<117/16$ on this interval, and hence
\[
\frac{\phi_{p_0}(\ell_{\beta_1}(y))-\phi_{p_0}(\alpha_0)}{y}
>-\frac1{2000}.
\]

Also $(\coth t(y)-1)/y>1/4$, $\ell_{\beta_1}(y)^{p_0-1}>1$, and the
last term in \eqref{eq:v12-R-beta} is bounded below by $-39/1000$. Therefore
\begin{equation}
\mathcal R_{5,\beta_1}(y)>1-\frac1{2000}-\frac{39}{1000}
=\frac{1921}{2000}>0
\qquad(0\le y\le1).
\label{eq:v12-R-n5-positive}
\end{equation}

The bounds \eqref{eq:v12-R-beta-positive}, \eqref{eq:v12-R-n4-positive},
and \eqref{eq:v12-R-n5-positive} show that in every dimension $n\ge4$, for
the selected slope $\beta_1$, there exists ${c_n^{\mathrm{out}}}>0$ such that
{
\begin{equation}
\mathcal R_{n,\beta_1}(y)\ge2c_n^{\mathrm{out}}
\qquad(0\le y\le1).
\label{eq:v12-R-selected-slope-positive}
\end{equation}
}

For the actual sequence put
\[
q_j \coloneqq \alpha_{p_j}=\frac{n-1}{p_j},
\qquad
\widehat d_j \coloneqq \beta_1-q_j,
\qquad
\ell_j(t) \coloneqq q_j+\widehat d_jE(t),
\]
and
\[
\Phi_j(t) \coloneqq 
\exp\left(-q_j(t-1)-\frac{\widehat d_j}{2}(1-E(t))\right).
\]

Notice, as $p_j\uparrow p_0$, we have $q_j\ge\alpha_0>a$ for all $j$ and $|\widehat d_j|$ being uniformly bounded, we obtain
\begin{equation}\label{eq:growth-outer-barrier}
\Phi_j(t)\le C_ne^{-q_j(t-1)}\le C_ne^{-a(t-1)}.
\end{equation}

Then
\begin{equation}
-\frac{\Phi_j'}{\Phi_j}=\ell_j,
\qquad
\ell_j'=-2\widehat d_jE,
\qquad
\ell_j(1)=\beta_1,
\qquad
\Phi_j(1)=1.
\label{eq:v12-outer-log-slope-seq}
\end{equation}

Define
\begin{align}
\mathcal R_j(y) \coloneqq &
\frac1y\Bigl[
\phi_{p_j}(q_j+\widehat d_jy)-\phi_{p_j}(q_j)+(n-1)(\coth t(y)-1)(q_j+\widehat d_jy)^{p_j-1}
\notag\\
&\qquad -2(p_j-1)\widehat d_jy(q_j+\widehat d_jy)^{p_j-2}
\Bigr].
\label{eq:v12-Rj}
\end{align}

Using \eqref{eq:v12-outer-log-slope-seq} and \eqref{eq:v12-Rj}, a direct computation gives
\begin{align}
\frac{-\Delta_{p_j,g}\Phi_j-\lambda_j\Phi_j^{p_j-1}}
{\Phi_j^{p_j-1}}
&=
\phi_{p_j}(\ell_j)-\lambda_j
+(n-1)(\coth t-1)\ell_j^{p_j-1}
-2(p_j-1)\widehat d_jE\ell_j^{p_j-2}\notag\\&=\phi_{p_j}(q_j)-\lambda_j
+E(t)\,\mathcal R_j(E(t)).
\label{eq:v12-outer-residual}
\end{align}

The first quotient in \eqref{eq:v12-Rj} has the integral representation
\[
\frac{\phi_{p_j}(q_j+\widehat d_jy)-\phi_{p_j}(q_j)}{y}
=\widehat d_j\int_0^1\phi_{p_j}'(q_j+s\widehat d_jy)\,ds,
\]
so $\mathcal R_j$ extends continuously to $[0,1]$. Since
$p_j\to p_0$, $q_j\to\alpha_0$, and
$\widehat d_j\to\beta_1-\alpha_0$, we have uniform convergence
\[
\mathcal R_j\longrightarrow\mathcal R_{n,\beta_1}
\qquad\text{on }[0,1].
\]

Hence \eqref{eq:v12-R-selected-slope-positive} gives, for all sufficiently large $j$,
\begin{equation}
\mathcal R_j(y)\ge c_n^{\mathrm{out}}
\qquad(0\le y\le1,\,n\ge4).
\label{eq:v12-Rj-positive}
\end{equation}

By the choice of $q_j$, $\phi_{p_j}(q_j)-\lambda_j=\Lambda_{p_j}-\lambda_j>0$. Therefore \eqref{eq:v12-outer-residual} and \eqref{eq:v12-Rj-positive} imply
\begin{equation}
-\Delta_{p_j,g}\Phi_j-\lambda_j\Phi_j^{p_j-1}
\ge {c_n^{\mathrm{out}}}E(t)\Phi_j^{p_j-1},
\qquad t\ge1.
\label{eq:v12-outer-homogeneous-super}
\end{equation}

Under the notation \eqref{eq:v12-rescaled-operator}, the exact rescaled equation \eqref{eq:exact-rescaled-equation} is $\mathcal L_{\varepsilon_j,p_j,\lambda_j}w_j=w_j^{p_j^\star-1}$ with $w_j=w_{\varepsilon_j}$. Now let
\[
z_j(r) \coloneqq \varepsilon_j^{\beta_0}\Phi_j(\varepsilon_jr).
\]

Using \eqref{eq:v12-outer-homogeneous-super}, the change of variables $t=\varepsilon_jr$ gives the exact scaling identity
\begin{align}
\mathcal L_{\varepsilon_j,p_j,\lambda_j}z_j
={}&
\varepsilon_j^{\beta_0(p_j-1)+p_j}
\left[-\Delta_{p_j,g}\Phi_j(t)-\lambda_j\Phi_j(t)^{p_j-1}\right]
\notag\\
\ge{}&
 {c_n^{\mathrm{out}}}\varepsilon_j^{p_j}E(t)z_j(r)^{p_j-1},
\qquad t=\varepsilon_jr\ge1.
\label{eq:v12-outer-linear-super}
\end{align}

\smallskip
\noindent\textbf{Step 4 (Gluing and comparison).}
Define
\[
\mathcal V_j(r) \coloneqq 
\begin{cases}
 V_{\varepsilon_j}(r),&R_0\le r\le\varepsilon_j^{-1},\\[2mm]
 \varepsilon_j^{\beta_0}\Phi_j(\varepsilon_jr), &\hspace{6mm}r\ge\varepsilon_j^{-1}.
\end{cases}
\]

Because $\Phi_j(1)=1$ and $-\Phi_j'(1)/\Phi_j(1)=\beta_1$, the two pieces have matching value and derivative:
\[
\mathcal V_j(\varepsilon_j^{-1}-)
=\mathcal V_j(\varepsilon_j^{-1}+)=\varepsilon_j^{\beta_0},\quad
\mathcal V_j'(\varepsilon_j^{-1}-)
=\mathcal V_j'(\varepsilon_j^{-1}+)
=-\beta_1\varepsilon_j^{\beta_0+1}.
\]

Thus $\mathcal V_j\in C^1([R_0,\infty))$, and each piece is smooth up to $r=\varepsilon_j^{-1}$ from its own side. At this radius \eqref{eq:v12-inner-linear-super} and \eqref{eq:v12-outer-linear-super} hold with the respective one-sided second derivatives.

We first obtain the quantitative smallness of the critical coefficient which is needed for the comparison. The substitution $s=\varepsilon_jr$ gives $(\sinh s)^{n-1}ds=\varepsilon_j^n r^{n-1}A_{\varepsilon_j}(r)\,dr$. Since $(n-p_j)p_j^\star/p_j=n$ and $\|u_j\|_{p_j^\star}=1$, \eqref{eq:A-epsilon} gives
\begin{equation}
\mathfrak M_j
\coloneqq
\int_{\mathbb R^n}A_{\varepsilon_j}w_j^{p_j^\star}\,dx
=S_{\lambda_j,p_j}^{\,p_j^\star/(p_j^\star-p_j)}
=S_{\lambda_j,p_j}^{\,n/p_j}.
\label{eq:v12-rescaled-critical-mass}
\end{equation}

Because $S_{\lambda_j,p_j}<\SN{p_j}$ and $p_j\to p_0=\png$, an application of Lemma \ref{lem:euclidean-continuity} to \eqref{eq:v12-rescaled-critical-mass} entails
\[
\limsup_{j\to\infty}\mathfrak M_j
\le \SN{p_0}^{\,n/p_0}
=\int_{\mathbb R^n}U_{p_0}^{p_0^\star}\,dx.
\]

On the other hand, Lemma \ref{lem:concentrating-scale-profile} gives
$w_j\to U_{p_0}$ in $C^1([0,R])$ for every fixed $R$, while
$A_{\varepsilon_j}\to1$ locally uniformly. Hence
\[
\liminf_{j\to\infty}\mathfrak M_j
\ge
\int_{B_R}U_{p_0}^{p_0^\star}\,dx
\qquad(R>0).
\]

Letting $R\to\infty$ yields
\begin{equation}
\mathfrak M_j\longrightarrow
\int_{\mathbb R^n}U_{p_0}^{p_0^\star}\,dx.
\label{eq:v12-critical-mass-convergence}
\end{equation}
and, consequently by \eqref{eq:v12-critical-mass-convergence}, we have
\begin{equation}
\lim_{R\to\infty}\limsup_{j\to\infty}
\int_{|x|\ge R}A_{\varepsilon_j}w_j^{p_j^\star}\,dx=0.
\label{eq:v12-rescaled-critical-tightness}
\end{equation}

Since $w_j$ is radial, decreasing and $A_{\varepsilon_j}\ge1$, we see for $r\ge2R$,
\[
\begin{aligned}
r^nw_j(r)^{p_j^\star}&\lesssim_n|B_r\backslash B_{r/2}|\, w_j(r)^{p_j^\star}\\&
\le
\int_{r/2\le|x|\le r}A_{\varepsilon_j}(x)w_j(x)^{p_j^\star}\,dx\le
\int_{|x|\ge r/2}A_{\varepsilon_j}(x)w_j(x)^{p_j^\star}\,dx.
\end{aligned}
\]

Using \eqref{eq:v12-rescaled-critical-tightness}, and the identity
$(p_j^\star-p_j)/p_j^\star=p_j/n$, we obtain
\begin{equation}
\lim_{R\to\infty}\limsup_{j\to\infty}
\sup_{r\ge R}
 r^{p_j}w_j(r)^{p_j^\star-p_j}=0.
\label{eq:v12-core-critical-smallness}
\end{equation}

Recall that, by \eqref{eq:v12-inner-linear-super} and
\eqref{eq:v12-outer-linear-super}, the respective pieces of the
glued barrier $\mathcal V_j$ satisfy
\begin{equation*}
\begin{aligned}
\mathcal L_{\varepsilon_j,p_j,\lambda_j}V_{\varepsilon_j}
&\ge c_n^{\mathrm{in}}r^{-p_j}V_{\varepsilon_j}^{p_j-1},
&&R_0\le r\le\varepsilon_j^{-1},\\
\mathcal L_{\varepsilon_j,p_j,\lambda_j}z_j
&\ge c_n^{\mathrm{out}}\varepsilon_j^{p_j}
E(\varepsilon_jr)z_j^{p_j-1},
&&r\ge\varepsilon_j^{-1}.
\end{aligned}
\end{equation*}

It remains to show that $w_j^{p_j^\star-p_j}$ is strictly smaller than these linear coefficients throughout the region $[R_0,\infty)$. For $t=\varepsilon_jr\ge2$, Lemma \ref{lem:uniform-critical-tail}, applied on the compact interval $\widetilde I$, gives
\[
\int_{\{s\ge t-1\}}u_j(s)^{p_j^\star}\,dV_g
\lesssim_n(1+t)^{M_n}e^{-\widetilde\kappa_n(t-1)},
\qquad
\widetilde\kappa_n\coloneqq
\inf_{p\in\widetilde I}\frac{p(n-1)}{n-p}>0.
\]

By the radial monotonicity of $w_j$ and the elementary inequality $\sinh s\ge\frac{1-e^{-2}}2 e^s$ for $s\ge1$, one has for $t=\varepsilon_jr\ge2$,
\[
\int_{r-\varepsilon_j^{-1}\le |x|\le r}A_{\varepsilon_j}(x)\,dx
=\omega_{n-1}\varepsilon_j^{-n}
\int_{t-1}^{t}(\sinh s)^{n-1}\,ds
\gtrsim_n\varepsilon_j^{-n}e^{(n-1)(t-1)}.
\]

Hence
\[
\begin{aligned}
\varepsilon_j^{-n}e^{(n-1)(t-1)}w_j(r)^{p_j^\star}&\lesssim_n\int_{r-\varepsilon_j^{-1}\le|x|\le r}
A_{\varepsilon_j}(x)w_j(x)^{p_j^\star}\,dx\\&\le
\int_{|x|\ge r-\varepsilon_j^{-1}}
A_{\varepsilon_j}(x)w_j(x)^{p_j^\star}\,dx=
S_{\lambda_j,p_j}^{n/p_j}
\int_{\{s\ge t-1\}}u_j(s)^{p_j^\star}\,dV_g.
\end{aligned}
\]

Therefore, for $t\ge2$,
\begin{equation}
w_j(r)^{p_j^\star-p_j}
\lesssim_n\varepsilon_j^{p_j}(1+t)^{M_np_j/n}
\exp\bigl[-\nu_j(t-1)\bigr],
\qquad
\nu_j\coloneqq\frac{p_j}{n}(n-1+\widetilde\kappa_n).
\label{eq:v12-outer-shell-critical-bound}
\end{equation}

Since $p_j\to p_0$, the limiting value of the exponent $\nu_j$ in
\eqref{eq:v12-outer-shell-critical-bound} is
\[
\nu_{n,\widetilde I}\coloneqq\lim_{j\to\infty}\nu_j
=\frac{p_0}{n}\bigl(n-1+\widetilde\kappa_n\bigr)
=2+\frac{p_0\widetilde\kappa_n}{n}>2.
\]

Hence there is $\sigma_n>0$ such that $\nu_j\ge2+\sigma_n$ for all sufficiently large $j$. Enlarging a fixed $T\ge2$, \eqref{eq:v12-outer-shell-critical-bound} therefore gives
{
\begin{equation}
w_j(r)^{p_j^\star-p_j}
\le
\frac{c_n^{\mathrm{out}}}{2}\varepsilon_j^{p_j}E(t)
\qquad(t\ge T)
\label{eq:v12-outer-critical-small-large-t}
\end{equation}
}
for all sufficiently large $j$.

On the remaining compact range $1\le t\le T$, use
\eqref{eq:v12-core-critical-smallness}. Since $\varepsilon_j\to0$, after discarding finitely
many terms we have $\varepsilon_j^{-1}\ge R_0$, so $r=t/\varepsilon_j\ge R_0$ on this range. Choose $\tau_n>0$ so small that \[
\tau_n
\sup_{\substack{p\in\widetilde I\\ 1\le t\le T}}
\frac{t^{-p}}{E(t)}
\le\frac{c_n^{\mathrm{out}}}{2}.
\]

By \eqref{eq:v12-core-critical-smallness}, after enlarging $R_0$ if necessary,
{
\begin{equation}
w_j(r)^{p_j^\star-p_j}
\le\tau_n r^{-p_j}
=\tau_n\varepsilon_j^{p_j}t^{-p_j}
\le\frac{c_n^{\mathrm{out}}}{2}\varepsilon_j^{p_j}E(t),
\qquad
1\le t\le T,
\label{eq:v12-outer-critical-small-t}
\end{equation}
}
for all sufficiently large $j$.
Combining the estimates \eqref{eq:v12-outer-critical-small-large-t} and \eqref{eq:v12-outer-critical-small-t},
{
\begin{equation}
w_j(r)^{p_j^\star-p_j}
\le\frac{c_n^{\mathrm{out}}}{2}\varepsilon_j^{p_j}E(\varepsilon_jr),
\qquad
r\ge\varepsilon_j^{-1}.
\label{eq:v12-outer-critical-smallness}
\end{equation}
}

Together with \eqref{eq:v12-core-critical-smallness}, after making $R_0$ larger once more if
necessary, we can assume
\begin{equation}
w_j(r)^{p_j^\star-p_j}
\le\frac14c_n^{\mathrm{in}} r^{-p_j}
\qquad
R_0\le r\le\varepsilon_j^{-1}.
\label{eq:v12-inner-critical-smallness}
\end{equation}

Fix $R_0$ after the preceding enlargements. Since $\varepsilon_j\to0$, we have $\varepsilon_jR_0\le1$ for all sufficiently large $j$ and thus \eqref{eq:v12-inner-boundary} continues to hold at this $R_0$.

By \eqref{eq:dutta-sandeep-alpha-range}, $q_j=(n-1)/p_j<\alpha_{\lambda_j,p_j}$. For each fixed $j$, the definition of $\Phi_j$ gives $\Phi_j(t)\asymp e^{-q_jt}$ as $t\to\infty$. Hence \eqref{eq:dutta-sandeep-asymptotics} gives
\[
\frac{w_j(r)}{\mathcal V_j(r)}
=O_j\!\left(e^{-(\alpha_{\lambda_j,p_j}-q_j)\varepsilon_j r}\right)
\longrightarrow0\qquad(r\to\infty).
\]

Thus there exists $R_j>\varepsilon_j^{-1}$ such that
\begin{equation}
w_j(r)<\mathcal V_j(r)
\qquad(r\ge R_j).\label{eq:v12-outer-boundary}
\end{equation}

Set
\[
m_j(r)\coloneqq r^{n-1}A_{\varepsilon_j}(r),
\qquad
\eta_j\coloneqq\varepsilon_j^{p_j}\lambda_j,
\]
and define
\[
 b_j(r)\coloneqq
\begin{cases}
c_n^{\mathrm{in}} r^{-p_j},&R_0\le r\le\varepsilon_j^{-1},\\[1mm]
\displaystyle
c_n^{\mathrm{out}}\varepsilon_j^{p_j}E(\varepsilon_jr),&r>\varepsilon_j^{-1}.
\end{cases}
\]

Then the exact equation \eqref{eq:exact-rescaled-equation} for $w_j$ and the smallness estimates \eqref{eq:v12-outer-critical-smallness}, \eqref{eq:v12-inner-critical-smallness} imply, on $[R_0,\infty)$,
\begin{equation}
\mathcal L_{\varepsilon_j,p_j,\lambda_j}w_j
=w_j^{p_j^\star-1}
\le \frac12  b_j(r)w_j^{p_j-1},
\label{eq:v12-linear-subsolution}
\end{equation}
while \eqref{eq:v12-inner-linear-super} and \eqref{eq:v12-outer-linear-super} give
\begin{equation}
\mathcal L_{\varepsilon_j,p_j,\lambda_j}\mathcal V_j(r)
\ge b_j(r)\mathcal V_j(r)^{p_j-1}
\qquad(r\ge R_0).
\label{eq:v12-linear-supersolution}
\end{equation}

At $r=\varepsilon_j^{-1}$, in \eqref{eq:v12-linear-supersolution} and throughout the comparison below, the value of $\mathcal L_{\varepsilon_j,p_j,\lambda_j}$ applied to $\mathcal V_j$ or any positive constant multiple of $\mathcal V_j$ is its limit from the left. This limit exists by the smoothness of the inner piece up to its right endpoint, and the inner bound \eqref{eq:v12-inner-linear-super} applies there since $b_j(\varepsilon_j^{-1})=c_n^{\mathrm{in}}\varepsilon_j^{p_j}$.

Suppose that $w_j>\mathcal V_j$ somewhere on $[R_0,R_j]$. The ratio $w_j/\mathcal V_j$ is continuous on $[R_0,R_j]$, since $\mathcal V_j>0$. Its maximum is greater than $1$, whereas, by \eqref{eq:v12-inner-boundary}, \eqref{eq:v12-outer-boundary}, its values at $R_0$ and $R_j$ are strictly less than $1$. It therefore attains its maximum at some $r_0\in(R_0,R_j)$. 

Set
\[
z(r)\coloneqq
\frac{w_j(r_0)}{\mathcal V_j(r_0)}\,\mathcal V_j(r).
\]

By the choice of $r_0$,
\[
w_j(r)\le z(r)\quad(R_0\le r\le R_j),
\qquad
w_j(r_0)=z(r_0)>0.
\]

Both functions are $C^1$ at $r_0$, including when $r_0=\varepsilon_j^{-1}$, since the two pieces of $\mathcal V_j$ have matching first derivatives there. Thus $w_j-z$ attains an interior maximum at $r_0$ and $w_j'(r_0)=z'(r_0)$.

To compare the second derivatives, take $h>0$ sufficiently small that $[r_0-h,r_0]$ lies in a single smooth piece of $z$, including its endpoint. Taylor's formula from the left and the equalities of values and first derivatives at $r_0$ give
\[
0\ge w_j(r_0-h)-z(r_0-h)
=\frac{h^2}{2}\bigl(w_j''(r_0)-z''(r_0-)\bigr)+o(h^2)
\qquad(h\downarrow0).
\]

Consequently $w_j''(r_0)\le z''(r_0-)$. Since $p_j>2$, the map $s\mapsto |s|^{p_j-2}s$ is $C^1$ on $\mathbb R$ with derivative $(p_j-1)|s|^{p_j-2}$. Expanding \eqref{eq:v12-rescaled-operator} at $r_0$, the terms containing $m_j'/m_j$ agree for $w_j$ and $z$ because $w_j'(r_0)=z'(r_0)$, and the terms containing $\eta_j$ agree because $w_j(r_0)=z(r_0)$. Hence
\[
\begin{aligned}
\mathcal L_{\varepsilon_j,p_j,\lambda_j}w_j(r_0)
 -\mathcal L_{\varepsilon_j,p_j,\lambda_j}z(r_0)
=-(p_j-1)|w_j'(r_0)|^{p_j-2}
  \bigl(w_j''(r_0)-z''(r_0-)\bigr)
\ge0.
\end{aligned}
\]

On the other hand, the operator in \eqref{eq:v12-rescaled-operator} is homogeneous of degree $p_j-1$ under multiplication by a positive constant. Therefore \eqref{eq:v12-linear-supersolution} and $z(r_0)=w_j(r_0)$ yield
\[
\mathcal L_{\varepsilon_j,p_j,\lambda_j}z(r_0)
=
\left(\frac{w_j(r_0)}{\mathcal V_j(r_0)}\right)^{p_j-1}
\mathcal L_{\varepsilon_j,p_j,\lambda_j}\mathcal V_j(r_0)
\ge b_j(r_0)w_j(r_0)^{p_j-1}.
\]

Combining these inequalities with \eqref{eq:v12-linear-subsolution} gives
\[
b_j(r_0)w_j(r_0)^{p_j-1}
\le \mathcal L_{\varepsilon_j,p_j,\lambda_j}w_j(r_0)
\le \frac12 b_j(r_0)w_j(r_0)^{p_j-1},
\]
which is impossible since $b_j(r_0)>0$ and $w_j(r_0)>0$. Thus $w_j\le\mathcal V_j$ on $[R_0,R_j]$. Together with $w_j<\mathcal V_j$ for $r\ge R_j$, this proves
\begin{equation}
w_j(r)\le\mathcal V_j(r)
\qquad(r\ge R_0).
\label{eq:v12-global-comparison}
\end{equation}

Combining the pointwise comparison \eqref{eq:v12-global-comparison} with the uniform boundedness of $w_j$ on the fixed interval $[1,R_0]$ yields \eqref{eq:two-scale-core-decay}. The estimate \eqref{eq:two-scale-far-decay} follows from \eqref{eq:v12-global-comparison} and \eqref{eq:growth-outer-barrier} with the choice of $a$ in Step~1. The exponent inequalities are precisely \eqref{eq:v12-beta-choice} and \eqref{eq:v12-a-choice}. The proof is complete.
\end{proof}

\begin{lemma}[Critical-mass defect]
\label{lem:two-scale-implies-localization}
For the family in Lemma \ref{lem:two-scale-decay}, with $p_0=\png$ and $\Delta M_{\varepsilon_j}$ as in Lemma~\ref{lem:rescaled-pohozaev},
\begin{equation}
\frac{\Delta M_{\varepsilon_j}}{\varepsilon_j^2}
\longrightarrow
\frac{n-1}{6}\omega_{n-1}
\int_0^\infty r^{n+1}U_{p_0}^{p_0^\star}\,dr
=\frac{n-1}{6}\omega_{n-1}M_{2,p_0}^{(0)}.
\label{eq:derived-mass-defect-limit}
\end{equation}
The moment on the right is finite by Lemma~\ref{lem:beta-formulas}.
\end{lemma}

\begin{proof}
Write $p=p_j$, $\varepsilon=\varepsilon_j$, and use radial coordinates, with the factor $\omega_{n-1}$ suppressed. Put
\[
\kappa\coloneqq\min\left\{
\inf_{p\in\widetilde I}(\beta_0p^\star-n-2),\,
\inf_{p\in\widetilde I}(ap^\star-n+1)\right\}>0,
\]
where positivity follows from \eqref{eq:two-scale-exponent-gaps}. Fix $R\ge1$. On $R<r\le\varepsilon^{-1}$, \eqref{eq:inner-weight-bound} and \eqref{eq:two-scale-core-decay} give
\[
\varepsilon^{-2}
\int_{R<r\le\varepsilon^{-1}}
(A_\varepsilon-1)w_j^{p^\star}r^{n-1}\,dr
\lesssim
\int_R^\infty r^{n+1-\beta_0p^\star}\,dr
\lesssim R^{-\kappa}.
\]

For $r>\varepsilon^{-1}$, set $t=\varepsilon r$. By \eqref{eq:A-epsilon}, $0\le A_\varepsilon(r)-1\le C_ne^{(n-1)t}$ for $t>1$. Thus \eqref{eq:two-scale-far-decay} yields
\[
\begin{aligned}
\varepsilon^{-2}
\int_{r>\varepsilon^{-1}}
(A_\varepsilon-1)w_j^{p^\star}r^{n-1}\,dr
&\lesssim\varepsilon^{\beta_0p^\star-n-2}
\int_1^\infty t^{n-1}e^{-(ap^\star-n+1)t}\,dt\\
&\lesssim\varepsilon^\kappa
\int_1^\infty t^{n-1}e^{-\kappa t}\,dt
\lesssim\varepsilon^\kappa.
\end{aligned}
\]

Combining the two regions and restoring $\omega_{n-1}$ gives
\begin{equation}
\lim_{R\to\infty}\limsup_{j\to\infty}
\varepsilon_j^{-2}
\int_{|x|>R}
(A_{\varepsilon_j}-1)w_j^{p_j^\star}\,dx=0.
\label{eq:derived-weighted-localization}
\end{equation}

For each fixed $R>0$, the expansion in Lemma~\ref{lem:coefficient-inequalities} and the local convergence in Lemma~\ref{lem:concentrating-scale-profile}(b) give
\[
\varepsilon_j^{-2}
\int_{B_R}(A_{\varepsilon_j}-1)w_j^{p_j^\star}\,dx
\longrightarrow
\frac{n-1}{6}\omega_{n-1}
\int_0^Rr^{n+1}U_{p_0}^{p_0^\star}\,dr.
\]

Since $p_0<(n+2)/2$ for $n\ge4$, Lemma~\ref{lem:beta-formulas} gives $M_{2,p_0}^{(0)}<\infty$. Letting $j\to\infty$ and then $R\to\infty$, and using \eqref{eq:derived-weighted-localization}, proves \eqref{eq:derived-mass-defect-limit}.
\end{proof}

\begin{lemma}[Concentrating energy barrier]
\label{lem:concentrating-barrier}
For the concentrating family of Lemma \ref{lem:two-scale-decay}, there is $c_n>0$ such that, for all sufficiently large $j$,
\begin{equation}
\Qlambda{\lambda_j}{p_j}(u_j)
\ge
\SN{p_j}+c_n\varepsilon_j^2.
\label{eq:concentrating-barrier}
\end{equation}
\end{lemma}

\begin{proof}
For each $j$, write $p=p_j$ and $\varepsilon=\varepsilon_j$, and suppress the index $j$ throughout the proof. Set
\[
M\coloneqq\int_{\mathbb R^n}w^{p^\star}\,dx,
\qquad
G\coloneqq\int_{\mathbb R^n}|\nabla w|^p\,dx.
\]

Write $\Delta M=\Delta M_\varepsilon$ and $\Delta G=\Delta G_\varepsilon$, with $P_\varepsilon$, $\Delta M_\varepsilon$, and $\Delta G_\varepsilon$ defined in Lemma~\ref{lem:rescaled-pohozaev}. By \eqref{eq:derived-mass-defect-limit}, $\Delta M=O(\varepsilon^2)$. Moreover, $M+\Delta M=\mathfrak M_j$ in \eqref{eq:v12-critical-mass-convergence}, so
\[
M\longrightarrow\int_{\Rn}U_{p_0}^{p_0^\star}\,dx
=\omega_{n-1}M_{0,p_0}.
\]

Recalling that $\SN{p_0}=(\omega_{n-1}M_{0,p_0})^{p_0/n}$ and using $p\to p_0$, $\theta_p\to\theta_{p_0}$, and $M\to\omega_{n-1}M_{0,p_0}$, we obtain
\[
\SN{p}M^{\theta_p-1}
\longrightarrow
\SN{p_0}(\omega_{n-1}M_{0,p_0})^{\theta_{p_0}-1}
=
(\omega_{n-1}M_{0,p_0})^{p_0/n}
(\omega_{n-1}M_{0,p_0})^{-p_0/n}=1.
\]

In particular, $M$ and $M+\Delta M$ are bounded above and bounded away from zero for all sufficiently large $j$.

Since $\theta_p=p/\pstar$ remains in a compact subset of $(0,1)$, $M$ is bounded away from zero, and $\Delta M=O(\varepsilon^2)$, the function $x\mapsto x^{\theta_p}$ has a uniformly bounded second derivative on a fixed interval containing $M$ and $M+\Delta M$. Taylor's formula therefore gives
\[
(M+\Delta M)^{\theta_p}
=
M^{\theta_p}
+
\theta_pM^{\theta_p-1}\Delta M
+O((\Delta M)^2).
\]

As $(\Delta M)^2=O(\varepsilon^4)=o(\varepsilon^2)$, this becomes
\[
(M+\Delta M)^{\theta_p}
=
M^{\theta_p}
+
\theta_pM^{\theta_p-1}\Delta M
+o(\varepsilon^2).
\]

Multiplying by $\SN{p}$ and using $\SN{p}M^{\theta_p-1}=1+o(1)$, together with $\Delta M=O(\varepsilon^2)$, we obtain
\begin{equation}
\SN{p}(M+\Delta M)^{\theta_p}
=
\SN{p}M^{\theta_p}
+
\theta_p\Delta M
+o(\varepsilon^2).
\label{eq:concentrating-barrier-taylor}
\end{equation}

By the definitions of $w_\varepsilon$ and $A_\varepsilon$ in \eqref{eq:A-epsilon}, and the radial change-of-variable formula \eqref{eq:radial-change-of-variable}, we have
\begin{align*}
G+\Delta G-P_\varepsilon
&=S_{\lambda,p}^{\,p/(\pstar-p)}
  \Qlambda{\lambda}{p}(u),\\
M+\Delta M
&=S_{\lambda,p}^{\,\pstar/(\pstar-p)}
  \int_{\Hhn}|u|^{\pstar}\,dV_g=S_{\lambda,p}^{\,\pstar/(\pstar-p)}\|u\|_{\pstar}^{\pstar}.
\end{align*}

Consequently,
\[
\begin{aligned}
\frac{G+\Delta G-P_\varepsilon}
     {(M+\Delta M)^{\theta_p}}
&=
\frac{S_{\lambda,p}^{\,p/(\pstar-p)}\Qlambda{\lambda}{p}(u)}
{\left(S_{\lambda,p}^{\,\pstar/(\pstar-p)}\|u\|_{\pstar}^{\pstar}\right)^{p/\pstar}}=\frac{\Qlambda{\lambda}{p}(u)}
{\|u\|_{\pstar}^{p}}.
\end{aligned}
\]

Under the normalization $\|u\|_{\pstar}=1$, it follows that
\[
\Qlambda{\lambda}{p}(u)-\SN{p}
=
\frac{
G-\SN{p}M^{\theta_p}
+
\Delta G-P_\varepsilon
-
\theta_p\Delta M
+
o(\varepsilon^2)
}
{(M+\Delta M)^{\theta_p}},
\]
where we have used \eqref{eq:concentrating-barrier-taylor} in the numerator.

The rescaling \eqref{eq:A-epsilon}, together with $A_\varepsilon\ge1$, and \eqref{eq:radial-change-of-variable} yields
\[G\le\int_{\Rn}A_\varepsilon|\nabla w|^p\,dx=S_{\lambda,p}^{\,p/(\pstar-p)}\int_{\Hhn}|\nabla_gu|^p\,dV_g<\infty.\]

Hence $w\in \dot W^{1,p}(\Rn)$. Inserting the Euclidean Sobolev inequality $G\ge\SN{p}M^{\theta_p}$ into the preceding identity gives
\begin{equation}
\Qlambda{\lambda}{p}(u)-\SN{p}
\ge
\frac{
\Delta G-P_\varepsilon-\theta_p\Delta M+o(\varepsilon^2)
}{(M+\Delta M)^{\theta_p}}.
\label{eq:concentrating-barrier-lower}
\end{equation}

We now use the exact balance \eqref{eq:balanced-energy-defect}. Restoring the index $j$ and writing $p_0=\png$, set
\begin{equation}
E_j\coloneqq
\Delta G_{\varepsilon_j}-P_{\varepsilon_j}
-\theta_{p_j}\Delta M_{\varepsilon_j}=
\int_{\Rn}\mathcal{K}_n(\varepsilon_jr)|\nabla w_j|^{p_j}\,dx
-\theta_{p_j}\Delta M_{\varepsilon_j}.\label{eq:concentrating-adapted-balance}
\end{equation}

By \eqref{eq:adapted-kernel-positive}, the gradient integrand is nonnegative everywhere. We treat the two different dimensional ranges separately.

\medskip
\noindent\textbf{Case $n\ge6$.}
For each fixed $R>0$, \eqref{eq:adapted-kernel-expansion} and Lemma~\ref{lem:concentrating-scale-profile}(b) give
\begin{equation}
\begin{aligned}
\lim_{j\to\infty}\varepsilon_j^{-2}
\int_{B_R}\mathcal{K}_n(\varepsilon_jr)|\nabla w_j|^{p_j}\,dx
&=
\frac{(n-1)(n-4)}{6(n+2)}\omega_{n-1}
\int_0^Rr^{n+1}|U_{p_0}'|^{p_0}\,dr.
\end{aligned}
\label{eq:concentrating-barrier-gradient-core}
\end{equation}

Discarding the nonnegative gradient integral outside $B_R$ in
\eqref{eq:concentrating-adapted-balance}, and using
\eqref{eq:derived-mass-defect-limit} and
$\theta_{p_j}\to\theta_{p_0}$, we obtain
\[
\liminf_{j\to\infty}\frac{E_j}{\varepsilon_j^2}
\ge
\frac{n-1}{6}\omega_{n-1}
\left(
\frac{n-4}{n+2}
\int_0^Rr^{n+1}|U_{p_0}'|^{p_0}\,dr
-\theta_{p_0}M_{2,p_0}^{(0)}
\right).
\]

Both second moments are finite when $n\ge6$. Letting $R\to\infty$ and applying \eqref{eq:endpoint-adapted-coefficient}, gives
\begin{equation}
\liminf_{j\to\infty}\frac{E_j}{\varepsilon_j^2}
\ge
\frac{n-1}{6}\omega_{n-1}
\left(
\frac{n-4}{n+2}M_{2,p_0}^{(1)}
-\theta_{p_0}M_{2,p_0}^{(0)}
\right)
=\Gamma_n>0.\label{eq:concentrating-barrier-defect}
\end{equation}

Hence $E_j\ge(\Gamma_n/2)\varepsilon_j^2$ for all sufficiently large $j$.

\medskip
\noindent\textbf{Case $n=4,5$.}
Since $w_j'<0$ on $(0,\infty)$, \eqref{eq:exact-rescaled-equation} gives
\[
\left(r^{n-1}A_{\varepsilon_j}(r)|w_j'(r)|^{p_j-1}\right)'
=r^{n-1}A_{\varepsilon_j}(r)
\left(\varepsilon_j^{p_j}\lambda_j w_j^{p_j-1}+w_j^{p_j^\star-1}\right)>0.
\]

Thus, for every $r\ge1$,
\[
r^{n-1}A_{\varepsilon_j}(r)|w_j'(r)|^{p_j-1}
\ge A_{\varepsilon_j}(1)|w_j'(1)|^{p_j-1}.
\]

The last quantity tends to $|U_{p_0}'(1)|^{p_0-1}>0$ by Lemma~\ref{lem:concentrating-scale-profile}(b). Since $p_j$ stays in a compact subinterval of $(1,n)$, we obtain
\begin{equation}
|w_j'(r)|^{p_j}
\gtrsim
\bigl(r^{n-1}A_{\varepsilon_j}(r)\bigr)^{-p_j/(p_j-1)}
\qquad(r\ge1).
\label{eq:concentrating-annular-gradient-lower}
\end{equation}

Set $\beta_{p}\coloneqq(n-p)/(p-1)$. On the annulus $\varepsilon_j^{-1}\le r\le2\varepsilon_j^{-1}$, put $t=\varepsilon_jr$. Then $r^{n-1}A_{\varepsilon_j}(r)=\varepsilon_j^{-(n-1)}(\sinh t)^{n-1}$. Using \eqref{eq:concentrating-annular-gradient-lower} and \eqref{eq:adapted-kernel-positive}, we therefore obtain \begin{align}
&\int_{\{\varepsilon_j^{-1}\le|x|\le2\varepsilon_j^{-1}\}}
\mathcal{K}_n(\varepsilon_jr)|\nabla w_j|^{p_j}\,dx\notag\\&\hspace{2em}\ge
c_n\varepsilon_j^{\beta_{p_j}}
\int_1^2
\mathcal{K}_n(t)t^{n-1}(\sinh t)^{-p_j(n-1)/(p_j-1)}\,dt
\ge \widetilde c_n\varepsilon_j^{\beta_{p_j}}.\label{eq:concentrating-annular-gradient}
\end{align}

The last constant is positive and independent of $j$, because $\mathcal{K}_n$ is continuous and positive on $[1,2]$ and $p_j$ ranges in a fixed compact interval.

At $p_0=\png$,
\[
\beta_{p_0}=\frac45\quad(n=4),
\qquad
\beta_{p_0}=\frac53\quad(n=5).
\]

Consequently, after discarding finitely many terms, there is $\eta_n>0$ such that $\beta_{p_j}\le2-\eta_n$. By \eqref{eq:derived-mass-defect-limit}, $\Delta M_{\varepsilon_j}=O(\varepsilon_j^2)$. Thus \eqref{eq:concentrating-adapted-balance}, \eqref{eq:adapted-kernel-positive}, and \eqref{eq:concentrating-annular-gradient} give
\[
E_j
\ge \widetilde c_n\varepsilon_j^{\beta_{p_j}}
-C_n\varepsilon_j^2
\ge\frac{\widetilde c_n}{2}
\varepsilon_j^{\beta_{p_j}}
\ge\frac{\widetilde c_n}{2}\varepsilon_j^2
\]
for all sufficiently large $j$, where we have used
$\varepsilon_j^{2-\beta_{p_j}}\le\varepsilon_j^{\eta_n}\to0$
and $\varepsilon_j<1$.

Combining the two cases and returning to the suppressed notation, there exists $c_n>0$ such that
\begin{equation}
\Delta G-P_\varepsilon-\theta_p\Delta M
\ge c_n\varepsilon^2
\label{eq:concentrating-barrier-balanced}
\end{equation}
for all sufficiently large $j$.

Finally, $M\to \omega_{n-1}M_{0,p_0}>0$ and $\Delta M=O(\varepsilon^2)$ imply that $(M+\Delta M)^{\theta_p}$ is bounded above by a positive constant independent of $j$, for all sufficiently large $j$. Therefore substituting \eqref{eq:concentrating-barrier-balanced} into \eqref{eq:concentrating-barrier-lower}, we obtain \eqref{eq:concentrating-barrier} with a positive constant $c_n$ independent of $j$. \end{proof}

\begin{proposition}[Concentrating branch contradiction]
\label{prop:concentrating-contradiction}
The concentrating branch is impossible.
\end{proposition}

\begin{proof}
By Lemma \ref{lem:concentrating-barrier}, $\Qlambda{\lambda_j}{p_j}(u_j)\ge\SN{p_j}+c_n\varepsilon_j^2>\SN{p_j}$ for all sufficiently large $j$, contradicting the construction $S_{\lambda_j,p_j}<\SN{p_j}$ and $\Qlambda{\lambda_j}{p_j}(u_j)=S_{\lambda_j,p_j}$.
\end{proof}

\section{Proofs of the main results}\label{sec:proofs}

\subsection{Completion of the endpoint extension}
\label{sec:completion}

\begin{proof}[Proof of Theorem \ref{thm:main}]
Put $p_0=\png$. We argue by contradiction. If the conclusion fails, then for every $m\ge1$ there exists
\[
p_m\in\left(p_0-\min\{m^{-1},\delta_n/2\},p_0\right]
\quad\text{such that}\quad
\SH{p_m}<\SN{p_m},
\]
where $I$ and $\delta_n$ are fixed as in \eqref{eq:parameter-interval}. After passing to a subsequence, we may assume that $p_j\uparrow p_0$.

Proposition \ref{prop:regularization-sequence} supplies parameters $0<\lambda_j<\Lambda_{p_j}$ and normalized positive radial extremals $u_j$ for which $S_{\lambda_j,p_j}<\SN{p_j}$, and $\Lambda_{p_j}-\lambda_j\to0$. By the uniform critical-tail estimate in Lemma \ref{lem:uniform-critical-tail}, after the isometric recentering already made in Section \ref{sec:step3}, no critical mass escapes to hyperbolic infinity.

Passing to a further subsequence, either $(u_j(o))_j$ is bounded or $u_j(o)\to\infty$. The first case is ruled out by Proposition \ref{prop:finite-scale-impossible}. We are therefore in the concentrating case $u_j(o)\to\infty$ and Proposition \ref{prop:concentrating-contradiction} then contradicts the existence of this branch.

Both alternatives are impossible. Thus no sequence of strict-gap exponents can converge to $p_0$ from below. There is consequently $\epsilon_n\in(0,\delta_n/2]$ such that $\SH{p}=\SN{p}$ for every $p\in(p_0-\epsilon_n,p_0]$, as required.\end{proof}

\begin{proposition}\label{prop:extension-dim3}
If $n=3$, there exists $\eta_3\in(0,2-\sqrt{3})$ such that $\Sh<\Sp$ for every $p\in[\sqrt{3},\sqrt{3}+\eta_3]$.
\end{proposition}

\begin{proof}
Let $n=3$ and $p=\sqrt{3}$, so that $n=p^2$ and $p<2$. Choose $\chi\in C_c^\infty([0,\infty))$ with $0\le\chi\le1$,
$\chi=1$ on $[0,1]$ and $\chi=0$ on $[2,\infty)$. For
$0<\varepsilon<1$, set
\[
u_\varepsilon(r)=\chi(r)\varepsilon^{-(n-p)/p}U_p(r/\varepsilon),
\qquad
G=\int_{\Rn}|\nabla U_p|^p\,dx,\qquad
M=\int_{\Rn}U_p^{\pstar}\,dx.
\]

Since $(n-p)/(p-1)=p$, \eqref{eq:euclidean-bubble-large-radius} gives $U_p(s)\asymp s^{-p}$ and $|U_p'(s)|\asymp s^{-p-1}$ for $s\ge1$. In particular, $|u_\varepsilon|+|u_\varepsilon'|\le C\varepsilon$ on $1\le r\le2$, since $(n-p)/p=p-1$. On $0\le r\le1$, $(\sinh r)^{n-1}\le r^{n-1}(1+Cr^2)$. Hence \eqref{eq:radial-change-of-variable} and the substitution $r=\varepsilon s$ give \[
\begin{aligned}
\int_{\Hhn}|\nabla_g u_\varepsilon|^p\,dV_g
&\le G+C\varepsilon^p
 +C\varepsilon^2\int_0^{1/\varepsilon}s^{n+1}|U_p'(s)|^p\,ds\\
&\le G+C\varepsilon^p
 +C\varepsilon^2\left(1+\int_1^{1/\varepsilon}s^{1-p}\,ds\right)
\le G+C\varepsilon^p.
\end{aligned}
\]

For the critical mass, $\sinh r\ge r$ and $\chi=1$ on $[0,1]$ give
\[
\int_{\Hhn}u_\varepsilon^{\pstar}\,dV_g
\ge M-\omega_{n-1}\int_{1/\varepsilon}^{\infty}
             s^{n-1}U_p(s)^{\pstar}\,ds
\ge M-C\varepsilon^{n/(p-1)},
\]
where $p\pstar-n=n/(p-1)>p$. On the other hand, restricting the
$L^p$ integral to $\varepsilon\le r\le1$ gives
\[
\int_{\Hhn}u_\varepsilon^p\,dV_g
\ge c\varepsilon^p\int_1^{1/\varepsilon}s^{n-1-p^2}\,ds
=c\varepsilon^p\log(1/\varepsilon).
\]

Since $M>0$ and $G=\Sp M^{\theta_p}$, these estimates yield
\[
\Qp(u_\varepsilon)-\Sp\|u_\varepsilon\|_{\pstar}^p
\le C\varepsilon^p-c\Lambda_p\varepsilon^p\log(1/\varepsilon)
<0
\]
for all sufficiently small $\varepsilon$.

Fix one such $\varepsilon>0$. By hyperbolic mollification, $u_\varepsilon$ can be approximated in $W^{1,p}\cap L^{\pstar}$ by functions in $\cch$. Thus some nonzero $\varphi\in\cch$ satisfies $\Qp(\varphi)<\Sp\|\varphi\|_{\pstar}^p$ at $p=\sqrt{3}$. For this fixed $\varphi$, both sides of the endpoint inequality, are continuous in $p$ near $\sqrt{3}$ by dominated convergence and Lemma~\ref{lem:euclidean-continuity}. The strict inequality therefore persists on $[\sqrt{3},\sqrt{3}+\eta_3]$ for some $\eta_3\in(0,2-\sqrt{3})$.
\end{proof}

\subsection{Nonattainment of the sharp constant}
\label{subsec:nonattainment}
We prove a nonattainment statement in the ordinary homogeneous Sobolev space $D^{1,p}$. The argument rests on the radial Euler--Lagrange equation at the spectral edge. We first establish the corresponding obstruction for radial Sobolev solutions.

\begin{lemma}[Nonexistence of radial Sobolev solutions at the spectral edge]
\label{lem:no-radial-edge-solution}
Let $1<p<n$, and let $\alpha_p=(n-1)/p$ be as above, so that $\Lambda_p=\alpha_p^p$. For every $c\ge0$, there is no nontrivial, nonnegative, radial nonincreasing function $u\in W^{1,p}(\Hhn)$ satisfying
\begin{equation}
-\Delta_{p,g}u-\Lambda_pu^{p-1}
=c\,u^{\pstar-1}
\qquad\text{weakly in }\Hhn.
\label{eq:edge-euler-lagrange}
\end{equation}
\end{lemma}

\begin{proof}
Write $r=d_g(x,o),\,u=u(r)$ for the radial profile and set $S(r)=(\sinh r)^{n-1}$. On every compact interval $[a,b]\subset(0,\infty)$, the function $S$ is bounded above and below by positive constants. The polar-coordinate formula \eqref{eq:radial-change-of-variable} therefore shows $u\in W^{1,p}((a,b))\hookrightarrow\mathrm{AC}([a,b])$. Thus $u\in\mathrm{AC}_{\mathrm{loc}}((0,\infty))$, and $\nabla_g u=u'(r)\partial_r$ a.e. on $\Hhn\setminus\{o\}$.

Fix $0<a<b<\infty$ and take $\varphi\in C_c^\infty((0,\infty))$ such that $\supp\varphi\Subset(a,b)$. Thus $\Phi(x)\coloneqq\varphi(d_g(x,o))\in\cch$, and is an admissible test function in the weak formulation of \eqref{eq:edge-euler-lagrange}. Since $\nabla_g\Phi=\varphi'(r)\partial_r$, \eqref{eq:radial-change-of-variable} gives after cancelling $\omega_{n-1}$, \begin{equation}
\int_0^\infty S(r)|u'|^{p-2}u'\varphi'\,dr
=\int_0^\infty S(r)
\bigl(\alpha_p^pu^{p-1}+cu^{\pstar-1}\bigr)\varphi\,dr,
\qquad \varphi\in C_c^\infty((0,\infty)).
\label{eq:edge-radial-weak}
\end{equation}

Define, almost everywhere on $(0,\infty)$,
\[
F(r)\coloneqq-S(r)|u'(r)|^{p-2}u'(r),
\qquad
G(r)\coloneqq S(r)\bigl(\alpha_p^pu(r)^{p-1}
+c\,u(r)^{\pstar-1}\bigr).
\]

Since $u\in W^{1,p}(\Hhn)$ and $1<p<n$, the Sobolev embedding gives $u\in L^{\pstar}(\Hhn)$; also $u\in L^p(\Hhn)$ by assumption. Hence, for every $R>0$, H\"older's inequality gives
\begin{equation*}
c\int_0^R S(r)u(r)^{\pstar-1}\,dr+\alpha_p^p\int_0^R S(r)u(r)^{p-1}\,dr\lesssim_{R,n,p,c}\|u\|_{\pstar}^{\pstar-1}+\|u\|_{p}^{p-1}<\infty.
\end{equation*}

Thus $G\in L^1((0,R))$ for every $R>0$. Since $u'\in L^p((a,b))$ and $S$ is bounded above and below there, we get $F\in L^{p/(p-1)}((a,b))\subset L^1((a,b))$. In particular, $F,G\in L^1_{\mathrm{loc}}((0,\infty))$. The radial weak formulation \eqref{eq:edge-radial-weak} is equivalent to
\[
-\int_0^\infty F(r)\varphi'(r)\,dr
=\int_0^\infty G(r)\varphi(r)\,dr,
\qquad \varphi\in C_c^\infty((0,\infty)),
\]
so that
\begin{equation}
F'=G\quad\text{in }\mathcal D'((0,\infty)).
\label{eq:edge-flux}
\end{equation}

Now $F,G\in L^1_{\mathrm{loc}}((0,\infty))$ and \eqref{eq:edge-flux} together imply $F\in W^{1,1}_{\mathrm{loc}}((0,\infty))\hookrightarrow\mathrm{AC}_{\mathrm{loc}}((0,\infty))$ and that $F'=G$ a.e. $r>0$. Since $u$ is continuous, we see $G$ is continuous and thus $F\in C^1((0,\infty))$ after a modification on a measure zero set. Moreover, $G\in L^1((0,R))$ shows that this $F$ extends absolutely continuously to $[0,R]$ for every $R>0$. In particular, the finite limit $F(0+)\coloneqq\lim_{r\downarrow0}F(r)$ exists. Thus $F\in\mathrm{AC}_{\mathrm{loc}}([0,\infty))\cap C^1((0,\infty))$.

Since $u$ is radially nonincreasing, $u'\le0$ almost everywhere, hence $F\ge0$ almost everywhere and, by continuity, everywhere on $(0,\infty)$. We claim that $F(0+)=0$. Otherwise, if $F(0+)>0$, by the definition of $F$, we obtain
\[
S(r)|u'(r)|^p
=F(r)^{\frac{p}{p-1}}S(r)^{-\frac1{p-1}}
\gtrsim r^{-\frac{n-1}{p-1}}.
\]

Now $p<n$ implies $(n-1)/(p-1)>1$, so the right-hand side is not integrable at the origin. This contradicts $u\in W^{1,p}(\Hhn)$. Therefore $F(0+)=0$; set $F(0)\coloneqq0$. Integrating \eqref{eq:edge-flux} from the origin now gives
\begin{equation}
F(r)=\int_0^r S(t)
\bigl(\alpha_p^pu(t)^{p-1}+c\,u(t)^{\pstar-1}\bigr)\,dt,
\qquad r\ge0.
\label{eq:edge-flux-integral}
\end{equation}

This identity holds for the absolutely continuous representative of $F$ at every $r\ge0$; the original flux definition agrees with it almost everywhere. Since $\alpha_p>0$ and $c\ge0$, \eqref{eq:edge-flux-integral} implies $F(r)\ge0$ for every $r\ge0$ and $u'\le0$ almost everywhere then gives
\[
u'(r)=-\left(\frac{F(r)}{S(r)}\right)^{\frac1{p-1}}
\quad\text{for a.e. }r>0.
\]

The right-hand side is continuous on $(0,\infty)$. As $u$ is locally absolutely continuous, its weak derivative therefore has this continuous representative. After choosing the corresponding representative of $u$, we have $u\in C^1((0,\infty))$ and last equality holds for all $r>0$.

By nontriviality, nonnegativity, radial monotonicity and continuity, there exists $R_0>0$ such that $u>0$ everywhere on $(0,R_0)$. This implies $F(r)>0$ for $r>0$. It follows that $u'(r)<0$ for every $r>0$.

We now claim $u$ cannot vanish at a finite positive radius: if $u(r_1)=0$ for some $r_1>0$, radial monotonicity and nonnegativity would give $u(r)=0$ for all $r\ge r_1$. Since $u\in C^1((0,\infty))$, we would then have $u'(r)=0$ for every $r>r_1$, and the pointwise flux identity would imply $F(r)=0$ there, contradicting $F(r)>0$. Therefore $u>0$ everywhere.

Since $F\in C^1((0,\infty))$ and $F/S>0$, the pointwise identity $u'=-(F/S)^{1/(p-1)}$ gives $u\in C^2((0,\infty))$. Thus $y(r)\coloneqq-u'(r)/u(r)$ is positive and belongs to $C^1((0,\infty))$. Differentiating $F=Sy^{p-1}u^{p-1}$ in \eqref{eq:edge-flux} and using $S'/S=(n-1)\coth r$, we obtain
\begin{equation}
(p-1)y^{p-2}y'
=\alpha_p^p-(n-1)y^{p-1}+(p-1)y^p-(n-1)(\coth r-1)y^{p-1}
+c\,u^{\pstar-p}
\label{eq:edge-logarithmic-derivative}
\end{equation}
for every $r>0$.

Consider $G_p(s)\coloneqq\alpha_p^p-(n-1)s^{p-1}+(p-1)s^p$ for $s>0$. A direct calculation gives $G_p'(s)=p(p-1)s^{p-2}(s-\alpha_p),\,G_p''(s)=p(p-1)s^{p-3}((p-1)s-\alpha_p(p-2))$ for $s>0$. In particular, $G_p'(\alpha_p)=0$ and $G_p''(\alpha_p)=p(p-1)\alpha_p^{p-2}>0$. Since $G_p'$ is negative on $(0,\alpha_p)$ and positive on $(\alpha_p,\infty)$, $G_p$ has a unique minimum at $s=\alpha_p$. As $G_p(\alpha_p)=0$, we obtain
\begin{equation}
G_p(s)\ge0\quad\text{ and }\quad G_p(s)=0\text{ if and only if }s=\alpha_p.
\label{eq:edge-algebraic-positivity}
\end{equation}

It follows that there are constants $c_1,c_2>0$, depending only on $n$ and $p$, such that
\begin{equation}
\begin{aligned}
G_p(s)&\ge c_1
&&\text{for }0<s\le\frac{\alpha_p}{2},\\
G_p(s)&\ge c_2s^p
&&\text{for }s\ge\frac{3\alpha_p}{2},\\
G_p(s)&\ge c_2(s-\alpha_p)^2
&&\text{for }\frac{\alpha_p}{2}\le s\le\frac{3\alpha_p}{2},
\end{aligned}
\label{eq:edge-algebraic-bounds}
\end{equation}
after decreasing $c_2$ if necessary.

We next use the identity \eqref{eq:edge-logarithmic-derivative} to show that $y$ is eventually trapped between $\alpha_p/2$ and $3\alpha_p/2$. Since $\coth r-1=O(e^{-2r})$ as $r\to\infty$, the first inequality in \eqref{eq:edge-algebraic-bounds}, together with \eqref{eq:edge-logarithmic-derivative} and $c\ge0$, gives $(p-1)y^{p-2}y'\ge c_1-Ce^{-2r}$ whenever $0<y\le\alpha_p/2$ and $r$ is sufficiently large. Increasing the initial radius, we therefore have $(y^{p-1})'=(p-1)y^{p-2}y'\ge c_1/2$ throughout this region. Thus $y^{p-1}$ reaches $(\alpha_p/2)^{p-1}$ in finite distance if it starts below that level, and the same differential inequality prevents a subsequent downward crossing. It follows that there is $R_1>0$ such that
\begin{equation}
y(r)\ge\frac{\alpha_p}{2}
\qquad(r\ge R_1).
\label{eq:edge-lower-slope}
\end{equation}

For the upper bound, the second inequality in \eqref{eq:edge-algebraic-bounds} and \eqref{eq:edge-logarithmic-derivative} imply, after increasing $R_1$ if necessary, that $(p-1)y^{p-2}y'\ge\frac{c_2}{2}y^p$ whenever $r\ge R_1$ and $y\ge3\alpha_p/2$. Here we have used $y^{p-1}\le 2(3\alpha_p)^{-1}y^p$ in this region to absorb the curvature term. Consequently, $y'\ge c_4y^2$ there, for some $c_4>0$. If $y$ reached this region, it would remain there and satisfy $(1/y)'\le-c_4$, forcing a blow-up at a finite radius. This is impossible because $u$ is positive and $C^1$ on compact subintervals of $(0,\infty)$. We have therefore shown that, for some $R\ge R_1>0$,
\begin{equation}
\frac{\alpha_p}{2}\le y(r)\le\frac{3\alpha_p}{2}
\qquad(r\ge R).
\label{eq:edge-slope-trapping}
\end{equation}

Set $h(r)\coloneqq y(r)-\alpha_p$. On the interval in \eqref{eq:edge-slope-trapping}, the last inequality in \eqref{eq:edge-algebraic-bounds} applies. Since $y$ is bounded above and below there, and $\coth r-1=O(e^{-2r})$, the identity \eqref{eq:edge-logarithmic-derivative}, after discarding the nonnegative term $c\,u^{\pstar-p}$, yields constants $a,b>0$ and possibly a larger $R$ such that
\begin{equation}
h'(r)\ge a h(r)^2-be^{-2r}
\qquad r\ge R.
\label{eq:edge-riccati}
\end{equation}

We claim that there is $A>0$ such that
\begin{equation}
h(r)\le Ae^{-r}
\qquad(r\ge R).
\label{eq:edge-one-sided-slope}
\end{equation}

Choose $A$ so large that $b\le aA^2/2$. If $h(r_0)>Ae^{-r_0}$ for some $r_0\ge R$, then, as long as $h(r)\ge Ae^{-r}$, \eqref{eq:edge-riccati} gives $h'(r)\ge\frac a2h(r)^2$. In particular, $(h(r)-Ae^{-r})'=h'(r)+Ae^{-r}>0$ on this interval. Therefore $h(r)>Ae^{-r}$ persists for all later radii. It follows that $(1/h)'\le-a/2$, which forces $h$ to blow up at a finite radius, contrary to the boundedness of $y$ in \eqref{eq:edge-slope-trapping}. This proves \eqref{eq:edge-one-sided-slope}.

Finally, put $w(r)\coloneqq e^{\alpha_pr}u(r)$. Then $\frac{w'(r)}{w(r)}=\alpha_p-y(r)=-h(r)$, and \eqref{eq:edge-one-sided-slope} gives
\begin{equation}
w(r)
=w(R)\exp\Big(-\int_R^r h(s)\,ds\Big)\ge w(R)\exp\Big(-Ae^{-R}\Big)>0,
\qquad r\ge R.
\label{eq:edge-positive-lower-bound}
\end{equation}

Thus $w$ is bounded away from zero on $(R,\infty)$. On the other hand, $u\in W^{1,p}(\Hhn)$ and $p\alpha_p=n-1$. Since $(\sinh r)^{n-1}\asymp e^{(n-1)r}$ as $r\to\infty$, we have
\[
\int_R^\infty |w(r)|^p\,dr
\le C\int_R^\infty |u(r)|^p(\sinh r)^{n-1}\,dr<\infty.
\]

This contradicts \eqref{eq:edge-positive-lower-bound}.
\end{proof}

\begin{proof}[Proof of Theorem \ref{thm:nonattainment}]
For $v\in\cch$, the $L^p$-Poincar\'e inequality gives $\|\nabla_gv\|_p^p\le\|v\|_p^p+\|\nabla_gv\|_p^p\le(1+\Lambda_p^{-1})\|\nabla_gv\|_p^p$. Thus the $L^p$-gradient norm and the $W^{1,p}(\Hhn)$ norm are equivalent on $\cch$. Taking completions and using the density of $\cch$ in $W^{1,p}(\Hhn)$ yields $D^{1,p}(\Hhn)=W^{1,p}(\Hhn)$ with equivalent norms. Moreover, the Poincar\'e inequality gives $\Qp(v)\ge0$ on $\cch$, hence $\Sh\ge0$ by its definition.

For $v\in W^{1,p}(\Hhn)$, choose $v_k\in\cch$ with $v_k\to v$ in $W^{1,p}(\Hhn)$. The Sobolev embedding gives $v_k\to v$ in $L^{\pstar}(\Hhn)$, while $\Qp(v_k)\to\Qp(v)$. Passing to the limit in $\Qp(v_k)\ge\Sh\,\|v_k\|_{\pstar}^p$ therefore proves the same inequality for $v$.

Suppose, to the contrary, that a nonzero extremal $u\in D^{1,p}(\Hhn)=W^{1,p}(\Hhn)$ exists. Replacing $u$ by $|u|$ does not change the variational quantities, so we may assume $u\ge0$. Let $u^\sharp$ denote its hyperbolic symmetric decreasing rearrangement about the fixed pole $o$. By equimeasurability and the hyperbolic P\'olya--Szeg\H{o} inequality (see \cite[Section~2, Eqs. (2.3), (2.4)]{Nguyen2018}),
\[
\|u^\sharp\|_p=\|u\|_p,
\quad
\|u^\sharp\|_{\pstar}=\|u\|_{\pstar},
\quad
\int_{\Hhn}|\nabla_g u^\sharp|^p\,dV_g
\le\int_{\Hhn}|\nabla_g u|^p\,dV_g.
\]

In particular, $u^\sharp\in W^{1,p}(\Hhn)$ and $\Qp(u^\sharp)\le\Qp(u)$. Since the inequality defining $\Sh$ holds on $W^{1,p}(\Hhn)$, and $u$ is an extremal, we obtain
\[
\Sh\|u^\sharp\|_{\pstar}^p
\le\Qp(u^\sharp)
\le\Qp(u)
=\Sh\|u\|_{\pstar}^p
=\Sh\|u^\sharp\|_{\pstar}^p.
\]

Thus $u^\sharp$ is itself a nonzero radial nonincreasing extremal. After multiplying $u^\sharp$ by a positive constant, we may assume $\|u^\sharp\|_{\pstar}=1$. The Euler--Lagrange equation for the quotient defining $\Sh$ then gives
\[
-\Delta_{p,g}u^\sharp-\Lambda_p(u^\sharp)^{p-1}
=\Sh(u^\sharp)^{\pstar-1}
\qquad\text{weakly in }\Hhn.
\]

Since $\Sh>0$, this contradicts Lemma \ref{lem:no-radial-edge-solution} with $c=\Sh$. Hence no such extremal exists.\end{proof}

\begin{remark}\label{rem:different completion}
For $p=2$ and $n\geq3$, the quadratic form $Q_2$ defines an energy norm on $\cch$. Completing $\cch$ in this norm gives a space containing $D^{1,2}(\Hhn)$ densely, with the same sharp constant $\SH{2}$. In dimension $n=3$ Benguria, Frank, and Loss proved that $S_{\Hh}(3,2)=\SN{2}$ and that the infimum remains unattained in the energy completion \cite[Theorem~1.1]{BenguriaFrankLoss}. For $n\geq4$, Mancini and Sandeep proved that $\SH{2}$ is attained in the energy completion \cite[Theorem~5.2]{ManciniSandeep}, as did Tertikas and Tintarev in the equivalent half-space Hardy--Maz'ya--Sobolev formulation \cite[Theorem~1.2]{TertikasTintarev}. By contrast, Theorem~\ref{thm:nonattainment} proves every such hyperbolic extremal lies outside $D^{1,2}(\Hhn)$.

For $1<p<n$ with $p\neq2$, the analogous construction fails because $\Qp(\cdot)^{1/p}$ is not a norm on $\cch$. To see this, fix a radial $\varphi\in\cch$ equal to $1$ on $r\leq2$ and to $0$ on $r\geq3$. Given $c>0$, choose a radial $\eta\in\cch$ positive on $r\leq3$, equal to $c$ on $r\leq1$, and equal to $r$ on $2\leq r\leq3$. Since $\eta>0$ on $\operatorname{supp}\varphi$ and $\eta'=1$ on $\operatorname{supp}\varphi'$, differentiation under the integral gives
\[
\begin{aligned}
\frac{1}{p(p-1)}
\left.\frac{d^2}{dt^2}\Qp(\eta+t\varphi)\right|_{t=0}
&=\int_{\Hhn}|\eta'|^{p-2}|\varphi'|^2\,dV_g
  -\Lambda_p\int_{\Hhn}|\eta|^{p-2}\varphi^2\,dV_g\\
&\leq\int_{\{2\leq r\leq3\}}|\varphi'|^2\,dV_g
  -\Lambda_p c^{p-2}\int_{\{r\leq1\}}dV_g.
\end{aligned}
\]

The right-hand side is negative for $c$ sufficiently small if $p<2$ and sufficiently large if $p>2$. Thus $\Qp$ is nonconvex, whereas the $p$th power of a norm is convex. To ask whether $\SH{p}$ is attained in a space larger than $D^{1,p}(\Hhn)$, one must therefore specify a topology for the completion and an extension of $\Qp$ to that space. See \cite[Section~4]{PinchoverTintarev2009} for related energy-space constructions.
\end{remark}

\appendix
\section{The second-order coefficient}
\label{app:second-order}

For $1<p<n$, define
\[
M_{0,p}\coloneqq\int_0^\infty U_p(r)^{p^\star}r^{n-1}\,dr.
\]

We also consider the possibly infinite second moments
\[
M_{2,p}^{(1)}\coloneqq\int_0^\infty r^{n+1}|U_p'(r)|^p\,dr,
\qquad
M_{2,p}^{(0)}\coloneqq\int_0^\infty r^{n+1}U_p(r)^{p^\star}\,dr.
\]

\begin{lemma}[Beta-function formulas]
\label{lem:beta-formulas}
Let $1<p<n$ and put $a=p/(p-1)$. The moment $M_{0,p}$ is finite throughout this range, and
\begin{equation}
M_{2,p}^{(0)}<\infty\ \Longleftrightarrow\ p<\frac{n+2}{2},
\qquad
M_{2,p}^{(1)}<\infty\ \Longleftrightarrow\ p<\frac{n+2}{3}.
\label{eq:euclidean-moment-ranges}
\end{equation}
Each second moment diverges logarithmically at its threshold and is infinite above it. In terms of the beta function defined in \eqref{def:beta-function},
\[
M_{0,p}=\frac{c_{n,p}^{\,p^\star}}{a}
\mathrm{B}\left(\frac{n(p-1)}p,\frac np\right).
\]
Whenever $1<p<(n+2)/2$, the mass second moment is finite and
\[
M_{2,p}^{(0)}=\frac{c_{n,p}^{\,p^\star}}{a}
\mathrm{B}\left(\frac{(n+2)(p-1)}p,\frac{n+2-2p}{p}\right).
\]
Whenever $p<(n+2)/3$, the gradient second moment is finite and
\[
M_{2,p}^{(1)}=\frac{c_{n,p}^{\,p}}{a}
\left(\frac{n-p}{p-1}\right)^p
\mathrm{B}\left(1+\frac{(n+2)(p-1)}p,\frac{n+2-3p}{p}\right).
\]
At $p_0=\png$, the mass second moment is finite for every $n\ge4$, whereas the gradient second moment is finite precisely for $n\ge6$.
\end{lemma}

\begin{proof}
By \eqref{eq:euclidean-bubble-large-radius}, one has for $r\ge1$,
\[
r^{n-1}U_p(r)^{\pstar}\asymp r^{-1-n/(p-1)},\quad
r^{n+1}U_p(r)^{\pstar}\asymp r^{1-n/(p-1)},\quad
r^{n+1}|U_p'(r)|^p\asymp r^{2-(n-1)/(p-1)}.
\]

All three integrands are integrable at the origin by \eqref{eq:euclidean-bubble-form} and \eqref{eq:euclidean-bubble-derivative}. The first asymptotic gives $M_{0,p}<\infty$ for $1<p<n$, and the last two give \eqref{eq:euclidean-moment-ranges}, including logarithmic divergence at the respective thresholds. Substitution of $p_0=2n/(n-1)$ in \eqref{eq:euclidean-moment-ranges} gives the stated dimensional ranges.

Use
\[
\int_0^\infty r^{m-1}(1+r^a)^{-\nu}\,dr
=\frac1a\mathrm{B}\left(\frac ma,\nu-\frac ma\right),
\]
valid when $0<m/a<\nu$. For $M_{0,p}$ use $m=n$ and $\nu=n$. For
$M_{2,p}^{(0)}$ use $m=n+2$ and $\nu=n$. For $M_{2,p}^{(1)}$, the extra
factor $r^a$ in $|U_p'|^p$ means that $m=n+2+a$. Substitution of~(cf. \eqref{eq:euclidean-bubble-form}, \eqref{eq:euclidean-bubble-derivative})
\[
U_p^{p^\star}=c_{n,p}^{\,p^\star}(1+r^a)^{-n},
\qquad
|U_p'|^p=c_{n,p}^{\,p}\left(\frac{n-p}{p-1}\right)^p
r^a(1+r^a)^{-n}
\]
gives the displayed formulas under the stated integrability conditions.
\end{proof}

\begin{proposition}[Positivity of the second-order coefficient]
\label{prop:endpoint-positivity}
Let $n\ge6$ and $p_0=\png=2n/(n-1)$. The coefficient associated with
\eqref{eq:balanced-energy-defect} and \eqref{eq:adapted-kernel-expansion}
satisfies
\begin{equation}
\Gamma_n
\coloneqq
\frac{n-1}{6}\omega_{n-1}
\left(
\frac{n-4}{n+2}M_{2,p_0}^{(1)}
-\theta_{p_0}M_{2,p_0}^{(0)}
\right)=
\frac{\omega_{n-1}\theta_{p_0}M_{2,p_0}^{(0)}}
{n+2-3p_0}>0.\label{eq:endpoint-adapted-coefficient}
\end{equation}
\end{proposition}

\begin{proof}
For $1<p<(n+2)/3$, \eqref{def:c_p} gives $c_{n,p}^{\,\pstar-p}=n\left(\frac{n-p}{p-1}\right)^{p-1}$. Set $x\coloneqq\frac{(n+2)(p-1)}p,\,y\coloneqq\frac{n+2-2p}{p}$. Then $x>0$ and $y>1$. In Lemma~\ref{lem:beta-formulas}, the beta factors of $M_{2,p}^{(0)}$ and $M_{2,p}^{(1)}$ are respectively $\mathrm{B}(x,y)$ and $\mathrm{B}(x+1,y-1)$. Hence the recursion $\mathrm{B}(x+1,y-1)=\frac{x}{y-1}\mathrm{B}(x,y)$ gives
\[
\frac{\mathrm{B}(x+1,y-1)}{\mathrm{B}(x,y)}
=\frac{x}{y-1}
=\frac{(n+2)(p-1)}{n+2-3p}.
\]

Substituting this ratio and the value of $c_{n,p}^{p-\pstar}$ into the two moment formulas yields
\[
\begin{aligned}
\frac{M_{2,p}^{(1)}}{\theta_pM_{2,p}^{(0)}}
=\frac{c_{n,p}^{p-\pstar}}{\theta_p}
\left(\frac{n-p}{p-1}\right)^p
\frac{\mathrm{B}(x+1,y-1)}{\mathrm{B}(x,y)}=\frac{n-p}{n\theta_p(p-1)}
\frac{(n+2)(p-1)}{n+2-3p}
=\frac{n+2}{n+2-3p},
\end{aligned}
\]
where the last equality uses $n\theta_p=n-p$. At $p=p_0$, this yields
\[
\frac{n-4}{n+2}M_{2,p_0}^{(1)}
-\theta_{p_0}M_{2,p_0}^{(0)}
=\theta_{p_0}M_{2,p_0}^{(0)}
\frac{3(p_0-2)}{n+2-3p_0}>0,
\]
since $p_0>2$ and $n+2-3p_0>0$ for $n\ge6$. Multiplication by $(n-1)\omega_{n-1}/6$, together with $(n-1)(p_0-2)=2$, proves \eqref{eq:endpoint-adapted-coefficient}.
\end{proof}

\section*{Acknowledgments} The author thanks IIT Bombay for providing ideal working conditions and expresses his gratitude to Mayukh Mukherjee and Saikat Mazumdar for stimulating discussions and useful comments on an earlier draft, as well as Harsh Prasad for raising a question that led to this work.

\bibliographystyle{acm}
\bibliography{bibliography}
\end{document}